\documentclass[12pt]{amsart}

\usepackage{amscd,amsmath,latexsym,amsthm,amsfonts,amssymb,graphicx,geometry,mathtools,mathrsfs,microtype,booktabs,array,longtable,enumitem}

\usepackage[T1]{fontenc}
\usepackage[utf8]{inputenc}
\usepackage[english]{babel}
\usepackage{lmodern}
\usepackage{microtype}
\usepackage{amsmath,amssymb,amsthm,mathtools}
\usepackage{enumitem}
\usepackage{hyperref}
\usepackage[nameinlink,noabbrev]{cleveref}

\allowdisplaybreaks

\numberwithin{equation}{section}
\newtheorem{theorem}{Theorem}[section]
\newtheorem{proposition}[theorem]{Proposition}
\newtheorem{lemma}[theorem]{Lemma}
\newtheorem{corollary}[theorem]{Corollary}
\theoremstyle{definition}
\newtheorem{definition}[theorem]{Definition}

\newtheorem{remark}[theorem]{Remark}
\newtheorem{question}[theorem]{Question}
\newcommand{\K}{\mathbb K}
\newcommand{\N}{\mathbb N}
\newcommand{\R}{\mathbb R}
\newcommand{\C}{\mathbb C}
\newcommand{\G}{[\N]^\infty}
\newcommand{\cc}{\mathfrak c}

\newcommand{\dist}{\operatorname{dist}}
\newcommand{\spanlin}{\operatorname{span}}
\newcommand{\Bcal}{\mathscr B}
\newcommand{\Wcal}{\mathscr W}

\newcommand{\ind}{\mathbf1}

\usepackage[pagewise]{lineno}

\begin{document}
\title[On the problem of \'Sliwa on normal sequences]{On the problem of \'Sliwa on normal sequences: Normal sequences without strongly normal subsequences}

\author[Araújo]{Gustavo Araújo}
\address[G. Araújo]{Departamento de Matem\'{a}tica \newline\indent
	Universidade Estadual da Para\'{i}ba \newline\indent
	Campina Grande - PB \newline\indent
	58.429-500 (Brazil)}
\email{gustavoaraujo@servidor.uepb.edu.br}

\author[Azevedo]{Mateus Azevedo}
\address[M. Azevedo]{Unidade Acad\^emica de Matemática \newline\indent
	Universidade Federal de Campina Grande \newline\indent
	Campina Grande - PB, Brazil \newline\indent
	58.429-900 (Brazil)}
\email{mateusimjs19@gmail.com}

\author[Barbosa]{Anderson Barbosa}
\address[A. Barbosa]{Departamento de Ciências Exatas e Tecnologia da Informação \newline\indent
	Universidade Federal Rural do Semi-\'Arido \newline\indent
	Rio Grande do Norte - RN \newline\indent
	59.515-000 (Brazil)}
\email{anderson.barbosa@ufersa.edu.br}

\author[Bezerra]{Flank D. M. Bezerra$^*$}
\address[F. Bezerra]{Departamento de Matem\'atica \newline\indent
	Universidade Federal da Para\'iba \newline\indent
	Jo\~ao Pessoa - PB \newline\indent
	58.051-900 (Brazil)}
\email{flank@mat.ufpb.br}

\subjclass[2020]{46B26, 46B45, 46B28, 03E05.}

\keywords{Normal sequence; strongly normal sequence; separable quotient; combinatorial Banach space; Schreier family; Banach-valued sequence space; spaceability.}

\thanks{$^*$Corresponding author.}

\thanks{G. Araújo was supported by Grant 2457/2026 from the Para\'iba State Research Foundation (FAPESq). F. Bezerra was partially supported by CNPq/Brasil through Grants 303039/2021-3 and 301466/2026-2.}

\begin{abstract}
\'Sliwa asked whether every normalized weak-star null sequence in a Banach dual admits a strongly normal subsequence. K\k{a}kol answered this negatively. Building on his constructions, we develop several mechanisms that produce large families of counterexamples. The first uses unbounded sublinear concave weights on block spaces $M_\phi(E_k)$ over arbitrary Banach spaces, and extends the atomic construction to all decreasing null weights with divergent sum, with closed linear families and stability under quotients and summable perturbations. The second uses $p$-convexified combinatorial spaces $Z_{\mathcal F,p}$ built from compact hereditary large families $\mathcal F$: the coordinate functionals form a normalized weakly null sequence with no strongly normal subsequence, and applying this to the Schreier families $\mathcal S_\alpha$ ($1\leq\alpha<\omega_1$) gives a transfinite hierarchy of examples. The third uses spaces of measures on compact metrizable spaces, yielding closed linear families isometric to $C(L)$ for any compact Hausdorff $L$, with applications to Bochner spaces, vector-valued continuous functions, operator spaces, and projective tensor products. For slowly decaying logarithmic increments, no subsequence is strongly $p$-normal for any finite $p\geq 1$, in contrast with the harmonic example. For the atomic construction, a subsequence is strongly $q$-normal if and only if the defining weight lies in $\ell_q$, so any prescribed finite critical exponent can be included or excluded. The negative answer itself is due to K\k{a}kol; our focus is the systematic extension and multiplicity of examples.
\end{abstract}

\maketitle

\tableofcontents

\section{Introduction and the precise question}

Throughout, $\K$ is $\R$ or $\C$, all Banach spaces are over $\K$, and $S_E$ and $B_E$ denote the unit sphere and closed unit ball of a normed space $E$. The dual $E^*$ consists of continuous linear scalar-valued functionals, and $E^{**}=(E^*)^*$. We use $\N=\{1,2,\ldots\}$.
The canonical embedding $J_E:E\to E^{**}$ is
\[
(J_Ex)(f)=f(x)\qquad(x\in E,\ f\in E^*).
\]
As usual, we identify $E$ with the isometric copy $J_E(E)\subset E^{**}$.
A Banach space $Y$ is called a \emph{predual} of a Banach space $X$ when a
specified isometric isomorphism identifies $Y^*$ with $X$.  Under this
identification, the canonical image $J_Y(Y)$ is a distinguished subspace of
$X^*=Y^{**}$.  For a scalar or vector family $x=(x_i)_{i\in I}$, its
\emph{support} is $\operatorname{supp}x=\{i\in I:x_i\neq0\}$; the family is
\emph{finitely supported} when this set is finite.
We write $c_{00}$ for the finitely supported scalar sequences and $c_0$ for
the scalar sequences converging to zero, with the supremum norm.
For any index set $I$, $e_i$ denotes the scalar family equal to one at $i$
and zero elsewhere, and $\mathbf1_A$ denotes the characteristic function
of a set $A$. An isomorphism of Banach spaces is a bounded linear bijection
with bounded inverse; an isometric isomorphism additionally preserves norms.
A family in a metric space is $\varepsilon$-separated if distinct members
have distance at least $\varepsilon>0$.

\begin{definition}
	A sequence $f=(f_n)\subset S_{E^*}$ is \emph{normal} if $f_n(x)\to0$ for every $x\in E$, that is, if it is null in the weak-star topology $\sigma(E^*,E)$. It is \emph{strongly normal} if
	\[
	D(f)=\left\{x\in E:\sum_{n=1}^{\infty}|f_n(x)|<\infty\right\}
	\]
	is norm dense in $E$. A sequence in $E^*$ is \emph{weakly null} if $\Phi(f_n)\to0$ for every $\Phi\in E^{**}$.
\end{definition}
The set $D(f)$ is a linear subspace. Strong normality implies normality: if $d\in D(f)$, then
\[
\limsup_n|f_n(x)|\leq\limsup_n|f_n(d)|+\|x-d\|=\|x-d\|,
\]
and density permits $d\to x$. Weak nullity also implies weak-star nullity, by applying the canonical evaluation functionals from $E\subset E^{**}$.

\'Sliwa's characterization \cite[Theorem~3]{Sliwa} identifies the existence of a strongly normal sequence in $E^*$ with the existence of a separable infinite-dimensional quotient of $E$. Here a quotient means $E/M$, where $M$ is a closed linear subspace, endowed with the norm
\[
\|x+M\|_{E/M}=\inf_{m\in M}\|x-m\|=\dist(x,M).
\]
The \emph{separable quotient problem} asks whether every infinite-dimensional
Banach space has an infinite-dimensional separable quotient.  Motivated by
the characterization above, \cite[p.~388]{Sliwa} asks whether every normal
sequence has a strongly normal subsequence. The question is also recorded in
\cite[Problem~7]{FKLS}.

K\k{a}kol \cite{Kakol} answers this extraction question negatively. His Theorem~A constructs a normalized weakly null sequence in $\ell_1(\Gamma)^*$ whenever $|\Gamma|\geq\cc$, where $\cc=2^{\aleph_0}$. His Proposition~4.1 gives another example in the full weak-$\ell_2$ sequence space with a Banach norm defined by finite sums. Both constructions exclude every subsequence by a quantitative failure of density.

The present manuscript develops those mechanisms in several directions. The main result, \Cref{thm:block}, allows arbitrary Banach-valued blocks and arbitrary independent norm-one functionals on the blocks. It covers powers, logarithmic weights, iterated logarithmic weights, and mixtures of these. \Cref{thm:atomic} gives a weighted atomic construction, including slowly decaying weights that lie in no $\ell_q$, $q<\infty$. \Cref{thm:spaceability,thm:atomiclinear} turn multiplicity into a closed-linear-subspace statement in a Banach space of sequences. \Cref{thm:compactmeasure,thm:continuousfamilies} give a construction in measure spaces in which the functionals come from the canonical continuous-function predual; this additional representation is explicit. A separate mechanism appears in \Cref{sec:combinatorial}: compact hereditary large families of finite subsets of $\N$ produce unrestricted $p$-convexified combinatorial spaces whose coordinate functionals are normalized weakly null extraction counterexamples. The higher-order Schreier families then yield a transfinite hierarchy indexed by $1\leq\alpha<\omega_1$. Finally, \Cref{thm:quotient,thm:perturb} generate further examples by quotient maps and perturbations.

The negative answer to the original question is already established in \cite{Kakol}; no priority claim for that answer is made here. The special cases inherited from that paper are identified explicitly. The extensions below are supplied with proofs, but a separate exhaustive novelty assessment would be needed before submission.

We do not seek a dual containing no strongly normal sequence at all. The assertions
\[
\exists f\ \forall\text{ subsequences of }f
\qquad\text{and}\qquad
\forall f\ \forall\text{ subsequences of }f
\]
are different. For an infinite-dimensional underlying space, the second assertion, for all normal $f$, would yield a negative solution of the separable quotient problem. None of our results asserts it.

The exact atomic criterion in \Cref{thm:atomicexact} sharpens the finite-exponent conclusions: membership of the defining weight in $\ell_q$ is equivalent to strong $q$-normality of any subsequence. \Cref{cor:criticalincluded,cor:criticalexcluded} then prescribe the critical exponent and its endpoint behaviour. Their proofs use weighted combinations and do not require the stronger growth hypothesis used for equal-coefficient combinations.

For $1\leq p<\infty$, a sequence $f=(f_n)\subset E^*$, and $B\in[\N]^\infty$ (the family of infinite subsets of $\N$), define
\[
D_{B,p}(f)=\{x\in E:(f_n(x))_{n\in B}\in\ell_p(B)\},
\qquad D_p(f)=D_{\N,p}(f).
\]
Here $\ell_p(B)$ has norm $(\sum_{n\in B}|a_n|^p)^{1/p}$. We call $f$ \emph{strongly $p$-normal} if $D_p(f)$ is norm dense in $E$. For normalized sequences, $p=1$ recovers strong normality. This terminology is used here as an explicit extension of \cite{Sliwa}; we make no claim of terminological priority. The established term \emph{weak-star $p$-summable} requires $D_p(f)=E$, not merely density; see \cite[Section~2]{Gabriyelyan}. Weak $p$-summability in $E^*$ instead requires $(\Phi(f_n))\in\ell_p$ for every $\Phi\in E^{**}$.

Minkowski's inequality shows that each domain is linear. Since $\ell_p\subset\ell_q$ for $p\leq q$, these domains increase with $p$, and strong $p$-normality implies strong $q$-normality. Indeed a summable $p$th power sequence is bounded, so $\sum|a_n|^q\leq\|a\|_\infty^{q-p}\sum|a_n|^p$. Set
\[
D_{B,<\infty}(f)=\bigcup_{1\leq p<\infty}D_{B,p}(f)
=\bigcup_{k=1}^{\infty}D_{B,k}(f).
\]
The integer union suffices by the preceding inclusion and is a linear subspace because its members form an increasing family. Non-density of this union implies failure of strong $p$-normality for every finite $p$; non-density of each separate domain alone does not justify non-density of their union.

If $\sup_n\|f_n\|=M<\infty$ and $D_p(f)$ is dense, then $f_n(x)\to0$ for every $x$: approximate $x$ by $y\in D_p(f)$ and use $\limsup_n|f_n(x)|\leq M\|x-y\|$. Thus normalized strongly $p$-normal sequences are normal. No finite-exponent assertion here includes $p=\infty$: the condition $(f_n(x))\in\ell_\infty$ holds for every $x$ whenever the sequence is norm bounded.

Equivalently, strong $p$-normality means that the analysis operator $A_pf=(x\mapsto(f_n(x)))$, with domain $D_p(f)$ and range in $\ell_p$, is densely defined. This operator is closed: if $x_j\to x$ in $E$ and $(f_n(x_j))_n\to a$ in $\ell_p$, coordinstewise continuity gives $a_n=f_n(x)$ for every $n$. If its domain is all of $E$, the closed graph theorem makes it bounded. Density alone does not imply this stronger conclusion: the coordinate functionals on $\ell_2$ have the dense proper domain $D_1=\ell_1$.

Our main additional conclusion, proved in \Cref{sec:allp}, is that one normalized weakly null sequence can satisfy
\[
\dist(z_B,D_{B,<\infty}(f))=1\quad\text{for every }B\in[\N]^\infty,
\qquad z_B\in S_E.
\]
The vector $z_B$ is independent of the summability exponent.

\section{A quantitative obstruction to strong normality}
Write $[\N]^\infty$ for the family of all infinite subsets of $\N$. For an infinite set $B=\{b_1<b_2<\cdots\}\subset\N$, write
\[
D_B(f)=\left\{x\in E:\sum_{j=1}^{\infty}|f_{b_j}(x)|<\infty\right\}.
\]
For a subset $A$ of a normed space, $\dist(x,A)=\inf_{a\in A}\|x-a\|$.

\begin{lemma}[Small coefficients and bounded combinations]\label{lem:obstruction}
	Let $(f_n)\subset E^*$. Suppose
	\[
	v_m=\sum_n\alpha_{m,n}f_n,
	\qquad \sup_m\|v_m\|\leq C<\infty,
	\qquad \sup_n|\alpha_{m,n}|\longrightarrow0,
	\]
	where each row $(\alpha_{m,n})_n$ has finite support. Then, for every $z\in E$,
	\begin{equation}\label{eq:distance}
		\limsup_m|v_m(z)|\leq C\,\dist(z,D(f)).
	\end{equation}
	In particular, if the left side is positive for some $z$, then $D(f)$ is not dense.
\end{lemma}
\begin{proof}
	Fix $x\in D(f)$. The number $\sum_n|f_n(x)|$ is finite and does not depend on $m$. The triangle inequality for the finite combination therefore gives
	\[
	|v_m(x)|=\left|\sum_n\alpha_{m,n}f_n(x)\right|
	\leq\sum_n|\alpha_{m,n}|\,|f_n(x)|
	\leq\left(\sup_n|\alpha_{m,n}|\right)\sum_n|f_n(x)|\longrightarrow0.
	\]
	For an arbitrary fixed $z\in E$, continuity and the uniform norm bound imply
	\[
	|v_m(z)|\leq |v_m(z-x)|+|v_m(x)|
	\leq C\|z-x\|+|v_m(x)|.
	\]
	The first term on the right is independent of $m$. Taking the limit superior gives $\limsup_m|v_m(z)|\leq C\|z-x\|$. This holds for every $x\in D(f)$; taking the infimum proves \eqref{eq:distance}. If the limit superior is positive, then $C>0$ and the distance is positive, so $z$ is outside the norm closure of $D(f)$.
\end{proof}
No normality assumption is needed in this lemma. The separation can also be realized by a continuous functional. If $\limsup_m|v_m(z)|>0$, choose $\eta>0$ and a subsequence $v_{m_j}$ with $|v_{m_j}(z)|\geq\eta$, and choose phases $\theta_j$ so that $\theta_jv_{m_j}(z)=|v_{m_j}(z)|$. The bounded family $\theta_jv_{m_j}$ has a weak-star convergent subnet by Banach--Alaoglu, with limit $v\in E^*$. Evaluation at $z$ gives $v(z)\geq\eta$, while for every $x\in D(f)$ the preceding proof gives $|\theta_jv_{m_j}(x)|\to0$, so $v(x)=0$. Thus $v$ is nonzero and annihilates $D(f)$. A subnet is used here; weak-star sequential compactness is not assumed.
A subnet of a net $(x_i)_{i\in I}$ means a net
$(x_{\varphi(j)})_{j\in J}$ obtained through a cofinal order-preserving map
$\varphi:J\to I$.  Thus the use of a subnet invokes compactness in its general
topological form and does not claim the existence of a convergent subsequence.

\begin{lemma}[The finite-exponent obstruction]\label{lem:pobstruction}
	Let $1\leq p<\infty$ and let $p'$ be its conjugate exponent, defined by $1/p+1/p'=1$, with $p'=\infty$ when $p=1$. Suppose $v_m=\sum_n\alpha_{m,n}f_n$ has finite coefficient rows, $\sup_m\|v_m\|\leq C$, and $\|\alpha_m\|_{p'}\to0$. Then
	\[
	\limsup_m|v_m(z)|\leq C\dist(z,D_p(f))\quad(z\in E).
	\]
	If the coefficient condition holds for every finite $p$, the same inequality holds with $D_{\N,<\infty}(f)$ in place of $D_p(f)$.
\end{lemma}
\begin{proof}
	For $x\in D_p(f)$, H\"older's inequality gives
	$|v_m(x)|\leq\|\alpha_m\|_{p'}\|(f_n(x))\|_p\to0$.
	Thus $\limsup_m|v_m(z)|\leq C\|z-x\|$, and taking the infimum proves the assertion. Under the simultaneous hypothesis, each $x$ in the union belongs to some finite-exponent domain, so the same limit is zero for that $x$. Taking the infimum over the union proves the final assertion. The argument applies to any subsequence by reindexing.
\end{proof}

\begin{corollary}\label{cor:largecomb}
	Suppose $S_m=\sum_n\beta_{m,n}f_n$ are finite combinations with $\sup_n|\beta_{m,n}|\leq1$, $\|S_m\|\to\infty$, and
	\[
	\limsup_m\frac{|S_m(z)|}{\|S_m\|}>0
	\]
	for a fixed $z\in E$. Then $D(f)$ is not dense and its distance from $z$ is at least this limit superior.
\end{corollary}
\begin{proof}
	Discard finitely many terms so that $\|S_m\|>0$. Define $v_m=S_m/\|S_m\|$ and $\alpha_{m,n}=\beta_{m,n}/\|S_m\|$. Then $\|v_m\|=1$ and
	\[
	\sup_n|\alpha_{m,n}|\leq\frac1{\|S_m\|}\longrightarrow0,
	\qquad |v_m(z)|=\frac{|S_m(z)|}{\|S_m\|}.
	\]
	The assertion follows from \Cref{lem:obstruction} with $C=1$.
\end{proof}
The fixed vector is essential. In $\ell_2$, with $f_n(x)=x_n$, the norm of $\sum_{n\leq m}f_n$ is $\sqrt m$, but $m^{-1/2}\sum_{n\leq m}|x_n|\to0$ for every fixed $x\in\ell_2$. Indeed, for $m>N$ this expression is at most
\[
m^{-1/2}\sum_{n\leq N}|x_n|+
\left(\sum_{n>N}|x_n|^2\right)^{1/2}.
\]
First let $m\to\infty$ and then $N\to\infty$. In this example $D(f)=\ell_1\cap\ell_2$ is dense.

\begin{lemma}[A weak-nullity test]\label{lem:weak}
	Suppose $(f_n)\subset E^*$ and $A(m)/m\to0$. Assume that for any distinct indices $n_1,\ldots,n_m$ and any scalars $|\varepsilon_j|=1$,
	\[
	\left\|\sum_{j=1}^m\varepsilon_j f_{n_j}\right\|\leq A(m).
	\]
	Then $(f_n)$ is weakly null.
\end{lemma}
\begin{proof}
	Suppose weak nullity fails. By its definition there is $\Phi\in E^{**}$ such that the scalar sequence $\Phi(f_n)$ does not tend to zero. Hence there are $\eta>0$ and strictly increasing indices $n_j$ such that $|\Phi(f_{n_j})|\geq\eta$ for every $j$. Set $\varepsilon_j=\overline{\Phi(f_{n_j})}/|\Phi(f_{n_j})|$ in the complex case, and choose the corresponding sign in the real case. These scalars have modulus one and satisfy $\varepsilon_j\Phi(f_{n_j})=|\Phi(f_{n_j})|$. Consequently,
	\[
	m\eta\leq\sum_{j=1}^m|\Phi(f_{n_j})|
	=\left|\Phi\left(\sum_{j=1}^m\varepsilon_j f_{n_j}\right)\right|
	\leq\|\Phi\|\left\|\sum_{j=1}^m\varepsilon_j f_{n_j}\right\|
	\leq\|\Phi\|A(m).
	\]
	Dividing by $m$ and taking $m\to\infty$ gives $\eta\leq0$, a contradiction.
\end{proof}

\section{Concave weights and full block spaces}
\begin{definition}\label{def:weight}
	A function $\phi:\N\cup\{0\}\to[0,\infty)$ is \emph{admissible} if $\phi(0)=0$, $\phi(1)=1$, the increments
	\[
	d_j=\phi(j)-\phi(j-1)
	\]
	are nonnegative and nonincreasing, and
	\begin{equation}\label{eq:weightconditions}
		\phi(m)\longrightarrow\infty,
		\qquad \frac{\phi(m)}m\longrightarrow0.
	\end{equation}
\end{definition}
The increments are in fact positive: once one were zero, all later increments would be zero, contradicting unboundedness. Moreover, $d_1=1$, $d_j\downarrow0$, and $\sum_jd_j=\infty$. Conversely, any non increasing positive sequence with $d_1=1$, $d_j\to0$, and divergent sum defines an admissible $\phi(m)=\sum_{j\leq m}d_j$. For completeness, if $d_j\downarrow0$, then for $m>J$,
\[
0\leq\frac{\phi(m)}m=\frac1m\sum_{j=1}^md_j
\leq\frac1m\sum_{j=1}^Jd_j+\sup_{j>J}d_j.
\]
First let $m\to\infty$ and then $J\to\infty$ to obtain sublinear growth. Conversely, monotonicity gives $0\leq d_m\leq\phi(m)/m$, proving $d_m\to0$ from the assumed sublinear limit. Discrete concavity also gives
\[
\frac{\phi(m+1)}{m+1}
=\frac{\phi(m)+d_{m+1}}{m+1}
\leq\frac{\phi(m)+\phi(m)/m}{m+1}
=\frac{\phi(m)}m.
\]
Thus $\phi(m)/m$ is nonincreasing, or equivalently $m/\phi(m)$ is nondecreasing.

Let $(E_k)_{k\geq1}$ be nonzero Banach spaces. Define the \emph{full block space}
\begin{equation}\label{eq:blockspace}
	M_\phi(E_k)=\left\{x=(x_k):x_k\in E_k,\quad
	\|x\|_\phi=\sup_{\substack{F\subset\N\\0<|F|<\infty}}
	\frac{\sum_{k\in F}\|x_k\|}{\phi(|F|)}<\infty\right\}.
\end{equation}
If every $E_k=E$, write $M_\phi(E)$; for scalar blocks write $M_\phi$. The space is defined by finiteness of the displayed norm, not by completing the finitely supported vectors.
A bounded operator $T:E\to F$ is said to \emph{attain its norm} if there is
$y\in S_E$ such that $\|Ty\|=\|T\|$; for a functional
$\xi\in E^*$ this means $|\xi(y)|=\|\xi\|$.

\begin{proposition}\label{prop:complete}
	The space $M_\phi(E_k)$ is Banach. Coordinate projections are contractive, and a vector supported in one block has norm equal to the norm of that block.
\end{proposition}
\begin{proof}
	For $x,y$ with finite norm and each finite nonempty $F$, the block triangle inequalities give
	\[
	\frac1{\phi(|F|)}\sum_{k\in F}\|x_k+y_k\|
	\leq\frac1{\phi(|F|)}\sum_{k\in F}\|x_k\|
	+\frac1{\phi(|F|)}\sum_{k\in F}\|y_k\|
	\leq\|x\|_\phi+\|y\|_\phi.
	\]
	The supremum proves the triangle inequality. Homogeneity is immediate from homogeneity of the block norms. The singleton $F=\{k\}$ gives $\|x_k\|\leq\|x\|_\phi$, so the norm separates points and coordinate projections are contractive. These estimates also show closure of the finite-norm set under vector addition and scalar multiplication. If $x$ is supported only in block $k$, every contribution to its norm is either zero or $\|x_k\|/\phi(|F|)\leq\|x_k\|$, while the singleton gives equality.
	
	Let $(x^{(r)})$ be norm Cauchy. Since $\|x_k^{(r)}-x_k^{(s)}\|\leq\|x^{(r)}-x^{(s)}\|_\phi$, completeness of $E_k$ gives a limit $x_k\in E_k$ for each $k$. Write $x=(x_k)$. Given $\varepsilon>0$, choose $r_0$ so that $\|x^{(r)}-x^{(s)}\|_\phi\leq\varepsilon$ for $r,s\geq r_0$. Fix $r\geq r_0$ and a finite nonempty $F$. For $s\geq r_0$,
	\[
	\sum_{k\in F}\|x_k^{(r)}-x_k^{(s)}\|\leq\varepsilon\phi(|F|).
	\]
	The sum is finite and each block converges in norm; taking $s\to\infty$ gives $\sum_{k\in F}\|x_k^{(r)}-x_k\|\leq\varepsilon\phi(|F|)$. Division by $\phi(|F|)$ and the supremum over $F$ yield $\|x^{(r)}-x\|_\phi\leq\varepsilon$. In particular the difference belongs to the space, so $x\in M_\phi(E_k)$, and the same inequality proves norm convergence.
\end{proof}

\begin{theorem}[Arbitrary block directions]\label{thm:block}
	Let $X=M_\phi(E_k)$, let $\nu:\N\to\N$ be injective, and choose arbitrary $\xi_n\in S_{E_{\nu(n)}^*}$. Set
	\[
	f_n(x)=\xi_n(x_{\nu(n)}).
	\]
	Then $(f_n)\subset S_{X^*}$ is weakly null. For every $B=\{b_1<b_2<\cdots\}\in\G$, there is $z_B\in S_X$ with
	\begin{equation}\label{eq:exactdistance}
		\dist(z_B,D_B(f))=1.
	\end{equation}
	In particular, no subsequence of $(f_n)$ is strongly normal. The choices of the block functionals are independent, and norm attainment is not required.
\end{theorem}
\begin{proof}
	The singleton estimate gives $\|f_n\|\leq1$. Testing on unit vectors in the $\nu(n)$th block with $|\xi_n|$ arbitrarily close to one gives $\|f_n\|=1$.
	
	For distinct $n_1,\ldots,n_m$ and $|\varepsilon_j|=1$,
	\begin{equation}\label{eq:signedblocks}
		\left|\sum_{j=1}^m\varepsilon_j f_{n_j}(x)\right|
		\leq\sum_{j=1}^m\|x_{\nu(n_j)}\|
		\leq\phi(m)\|x\|_\phi.
	\end{equation}
	Since $\phi(m)/m\to0$, \Cref{lem:weak} proves weak nullity.
	
	Fix $B$. Since $\|\xi_{b_j}\|=1$, the definition of the supremum gives a unit vector $w_j$ with $|\xi_{b_j}(w_j)|>1-1/(j+1)>0$. In the complex case put $y_j=\overline{\xi_{b_j}(w_j)}w_j/|\xi_{b_j}(w_j)|$; in the real case multiply by its sign. Then $\|y_j\|=1$ and $\xi_{b_j}(y_j)=|\xi_{b_j}(w_j)|$. In particular,
	\[
	\xi_{b_j}(y_j)\in\R,
	\qquad 1-\frac1{j+1}\leq\xi_{b_j}(y_j)\leq1.
	\]
	Define $(z_B)_{\nu(b_j)}=d_jy_j$, and set all remaining blocks to zero. For a set $F$ of $m$ blocks, its nonzero contributions are a selection of at most $m$ terms of the decreasing sequence $(d_j)$, so their sum is at most $\sum_{j\leq m}d_j=\phi(m)$. Equality holds when $F=\{\nu(b_1),\ldots,\nu(b_m)\}$. Thus $\|z_B\|_\phi=1$.
	
	Put $v_m=\phi(m)^{-1}\sum_{j\leq m}f_{b_j}$. By \eqref{eq:signedblocks}, $\|v_m\|\leq1$. Also
	\begin{equation}\label{eq:attainerror}
		1-\frac{\sum_{j\leq m}d_j/(j+1)}{\phi(m)}
		\leq v_m(z_B)\leq1.
	\end{equation}
	The error tends to zero. Indeed, for fixed $J<m$,
	\[
	\frac{\sum_{j\leq m}d_j/(j+1)}{\phi(m)}
	\leq\frac{\sum_{j\leq J}d_j/(j+1)}{\phi(m)}+\frac1{J+2}.
	\]
	Let $m\to\infty$ and then $J\to\infty$. Hence $v_m(z_B)\to1$. If $x\in D_B(f)$, then
	\[
	|v_m(x)|\leq\frac1{\phi(m)}\sum_{j=1}^\infty|f_{b_j}(x)|\longrightarrow0.
	\]
	It follows that $\|z_B-x\|\geq\lim_m|v_m(z_B-x)|=1$. Since $0\in D_B(f)$ and $\|z_B\|=1$, the distance is exactly one.
\end{proof}

\begin{remark}
	If the block functionals attain their norms, choose $\xi_{b_j}(y_j)=1$; then $v_m(z_B)=1$ for every $m$. The approximation in \eqref{eq:attainerror} is what permits completely arbitrary Banach blocks.
\end{remark}

\begin{proposition}\label{prop:nonseparable}
	Every $M_\phi(E_k)$ in \Cref{thm:block} is nonseparable.
\end{proposition}
\begin{proof}
	Choose $y_k\in S_{E_k}$ and an uncountable almost disjoint family $\mathcal A\subset\G$, meaning that distinct members have finite intersection. Such a family is obtained by identifying finite binary words with natural numbers and taking the initial segments of each infinite binary word. For $A=\{a_j\}$ put $(z_A)_{a_j}=d_jy_{a_j}$ and set all other blocks equal to zero. These are unit vectors. If $A\neq B$, evaluation on $\{a_1,\ldots,a_m\}$ gives
	\[
	\|z_A-z_B\|_\phi
	\geq\frac{\sum_{j=1}^m\|(z_A)_{a_j}-(z_B)_{a_j}\|}{\phi(m)}
	\geq1-\frac{\sum_{k\in A\cap B}\|(z_B)_k\|}{\phi(m)}.
	\]
	The numerator is fixed and finite, so $\|z_A-z_B\|_\phi\geq1$. This is an uncountable separated family.
\end{proof}

\subsection{Explicit choices of weights and blocks}
The following choices all satisfy \Cref{def:weight}:
\begin{align*}
	\phi(m)&=m^\alpha &&(0<\alpha<1),\\
	\phi(m)&=\left(\frac{\log(1+m)}{\log2}\right)^\beta &&(0<\beta\leq1),\\
	\phi(m)&=\frac{\log(1+\log(1+m))}{\log(1+\log2)},\\
	\phi(m)&=\sum_{j=1}^{m}\frac{\log2}{\log(j+1)}.
\end{align*}
Here is a verification of the scalar conditions. The function $t^\alpha$ is increasing and has second derivative $\alpha(\alpha-1)t^{\alpha-2}\leq0$ for $t>0$. The function $\log(1+t)$ has derivatives $1/(1+t)>0$ and $-1/(1+t)^2<0$. The function $u^\beta$ is increasing and concave for $0<\beta\leq1$. An increasing concave function composed with a concave function is concave: for $0\leq\theta\leq1$, first use concavity of the inner function, then monotonicity and concavity of the outer one. This proves concavity for all three displayed real functions on $[0,\infty)$. Restricting any such function to integers gives decreasing increments, since the midpoint inequality at $j$ implies $\phi(j+1)-\phi(j)\leq\phi(j)-\phi(j-1)$. The normalizing denominators give $\phi(1)=1$, and all three functions vanish at zero and tend to infinity. Sublinear growth for the power is $m^{\alpha-1}\to0$. For logarithms, $\log(1+m)/m^\varepsilon\to0$ for every $\varepsilon>0$, as follows by differentiating numerator and denominator in the corresponding real limit. Taking $\varepsilon=1/(2\beta)$ proves $\log(1+m)^\beta/m\to0$. Finally $\log(1+\log(1+m))\leq\log(1+m)$, which gives the third sublinear limit. For the last, the increments are positive decreasing, have first value one, and tend to zero. Moreover,
\[
\phi(m)\geq\frac{m\log2}{\log(m+1)}\longrightarrow\infty.
\]
If $\phi=\sum_{\ell=1}^r a_\ell\phi_\ell$ with $a_\ell\geq0$ and $\sum_\ell a_\ell=1$, its increments are the same convex combinations of the increments of the $\phi_\ell$. They are decreasing and nonnegative, and $\phi(0)=0$, $\phi(1)=1$. At least one coefficient is positive, so unboundedness holds. Also $\phi(m)/m=\sum_\ell a_\ell\phi_\ell(m)/m\to0$. Thus finite convex combinations of admissible weights are admissible. The last increment sequence belongs to no $\ell_q$ with $1\leq q<\infty$: eventually $(\log(n+1))^q\leq n$, so its $q$th powers dominate a positive multiple of $1/n$.

For clarity, by the \emph{weak-$\ell_p$ sequence space}, $1<p<\infty$, we
mean the Lorentz sequence space $\ell_{p,\infty}$ of all scalar sequences $x$
for which
\[
\sup_{m\geq1}m^{1/p}x_m^*<\infty,
\]
where $(x_m^*)$ is the nonincreasing rearrangement of $(|x_n|)$.  The
equivalent expression
\[
\sup_{m\geq1}m^{1/p-1}\sum_{j=1}^m x_j^*
=\sup_{0<|F|<\infty}|F|^{1/p-1}\sum_{k\in F}|x_k|
\]
is a Banach norm.  Hence, for powers, the choice
$\alpha=1-1/p$ gives precisely this finite-sum norm on weak-$\ell_p$.
The scalar choice $\alpha=1/2$ recovers
\cite[Proposition~4.1]{Kakol}. The present proof applies to all admissible weights and all nonzero blocks, including
\[
\K,\quad \ell_r\ (1\leq r\leq\infty),\quad L_r[0,1]\ (1\leq r\leq\infty),
\quad C[0,1],\quad \ell_1(\Lambda),
\]
or a different nonzero Banach space at every coordinate. Here $C[0,1]$ has the uniform norm and $L_r$ has its usual Lebesgue norm.

These choices need not give pairwise nonisomorphic spaces. What can be read directly from the formula is that, in the scalar case,
\begin{equation}\label{eq:fundamental}
	\left\|\sum_{k=1}^{m}e_k\right\|_\phi=\frac m{\phi(m)}.
\end{equation}
Indeed, a finite set of size $s$ contributes at most $\min(s,m)/\phi(s)$; monotonicity of $\phi$ and of $s/\phi(s)$ shows that this is at most $m/\phi(m)$. Thus weights whose ratios are unbounded in one direction yield norms not equivalent under the coordinate identity. This is not a claim of nonisomorphism under arbitrary linear maps.

\subsection{Other outer exponents}
The sum of block norms can be replaced by a finite $\ell_r$ norm for power weights. Fix $1<p<\infty$ and $1\leq r<p$, and set
\[
\|x\|_{p,r}=\sup_{0<|F|<\infty}
|F|^{1/p-1/r}\left(\sum_{k\in F}\|x_k\|^r\right)^{1/r}.
\]
Write $\|x\|_{p,1}$ for the norm in \eqref{eq:blockspace} with $\phi(m)=m^{1-1/p}$. Then
\begin{equation}\label{eq:outerequiv}
	\|x\|_{p,1}\leq\|x\|_{p,r}
	\leq(1-r/p)^{-1/r}\|x\|_{p,1}.
\end{equation}
The first inequality is H\"older's inequality on each finite set. For the second, let $t_1\geq\cdots\geq t_m$ be the block norms on such a set, arranged in decreasing order. The defining estimate for the largest $j$ of these blocks gives $jt_j\leq\|x\|_{p,1}j^{1-1/p}$, so $t_j\leq\|x\|_{p,1}j^{-1/p}$. Since $r/p<1$,
\[
\sum_{j=1}^m t_j^r\leq\|x\|_{p,1}^r\sum_{j=1}^m j^{-r/p}
\leq\|x\|_{p,1}^r\int_0^m t^{-r/p}\,dt
=\frac{\|x\|_{p,1}^r m^{1-r/p}}{1-r/p}.
\]
This proves \eqref{eq:outerequiv}. Equivalent norms have the same continuous functionals, the same weak and weak-star convergence, and the same dense sets. The block evaluations still have norm one, so all the extraction counterexamples persist for $\|\cdot\|_{p,r}$. The exact distance-one statement is asserted for the original norm; it is not automatically asserted for an arbitrary equivalent norm.

\subsection{Exponents depending on the finite set size}\label{sec:variable}
The following variation fits norms in which the inner exponents depend on $m=|F|$. Partition $\N$ into infinite disjoint sets $I_k$. For every $m,k$ and $i\in I_k$, choose a finite exponent $q_{m,k,i}\geq1$, with no uniform upper bound required. Define
\[
\rho_{m,k}(x)=\sum_{i\in I_k}|x_i|^{q_{m,k,i}}.
\]
This extended-valued convex function is the \emph{variable-exponent sequence
	modular} on the block $I_k$.  Its associated \emph{Luxemburg norm} is
\[
N_{m,k}(x)=\inf\left\{\lambda>0:
\rho_{m,k}(x/\lambda)
=\sum_{i\in I_k}\left(\frac{|x_i|}{\lambda}\right)^{q_{m,k,i}}\leq1\right\},
\qquad\inf\varnothing=\infty,
\]
and take the full space $V_\phi$ of sequences for which
\begin{equation}\label{eq:variable}
	\|x\|_V=\sup_{0<|F|<\infty}
	\frac1{\phi(|F|)}\sum_{k\in F}N_{|F|,k}(x)<\infty.
\end{equation}
It uses a single scale $\lambda$ for the whole block, rather than an
ill-defined power with a free coordinate index after summation.

\begin{proposition}\label{prop:variable}
	The space $V_\phi$ is Banach. For every choice of $i_k\in I_k$, the sequence $f_k(x)=x_{i_k}$ is normalized and weakly null, and every subsequence has a summability domain at distance one from a unit vector. The same holds after arbitrary scalar rotations of its terms.
\end{proposition}
\begin{proof}
	We first verify the properties of the block expressions, including the limit argument needed for completeness. For fixed $m,k$, call $\lambda>0$ admissible for $x$ if the series in the definition of $N_{m,k}(x)$ is at most one. If $\lambda$ is admissible, every $\lambda'\geq\lambda$ is admissible, since all summands decrease. In particular, if $N_{m,k}(x)<\lambda$, the definition of the infimum supplies an admissible number smaller than $\lambda$, and hence $\lambda$ itself is admissible.
	
	For any admissible $\lambda$ and any $i\in I_k$, the individual summand is at most one. Thus $|x_i|\leq\lambda$, and taking the infimum yields
	\begin{equation}\label{eq:variablecoord}
		|x_i|\leq N_{m,k}(x)\quad(i\in I_k),
		\qquad N_{m,k}(te_i)=|t|.
	\end{equation}
	The equality follows because, on a single coordinate, admissibility is exactly $(|t|/\lambda)^{q_{m,k,i}}\leq1$, or $\lambda\geq|t|$ when $t\neq0$. The zero case is immediate. A change of scale $\lambda=|a|\mu$ gives $N_{m,k}(ax)=|a|N_{m,k}(x)$ for $a\neq0$.
	
	Suppose $N_{m,k}(x),N_{m,k}(y)<\infty$, and choose $\lambda>N_{m,k}(x)$ and $\mu>N_{m,k}(y)$. For every $i\in I_k$, the triangle inequality and convexity of $t\mapsto t^{q_{m,k,i}}$ on $[0,\infty)$ give
	\begin{align*}
		\left(\frac{|x_i+y_i|}{\lambda+\mu}\right)^{q_{m,k,i}}
		&\leq\left(\frac{\lambda}{\lambda+\mu}\frac{|x_i|}{\lambda}
		+\frac{\mu}{\lambda+\mu}\frac{|y_i|}{\mu}\right)^{q_{m,k,i}}\\
		&\leq\frac{\lambda}{\lambda+\mu}\left(\frac{|x_i|}{\lambda}\right)^{q_{m,k,i}}
		+\frac{\mu}{\lambda+\mu}\left(\frac{|y_i|}{\mu}\right)^{q_{m,k,i}}.
	\end{align*}
	Summing over the block shows that the modular of $(x+y)/(\lambda+\mu)$ is at most $\lambda/(\lambda+\mu)+\mu/(\lambda+\mu)=1$. Therefore $N_{m,k}(x+y)\leq\lambda+\mu$. Letting the scales decrease to their infima proves the block triangle inequality.
	
	If $x\in V_\phi$, every $N_{m,k}(x)$ is finite: choose any $F$ of size $m$ containing $k$ to obtain $N_{m,k}(x)\leq\phi(m)\|x\|_V$. Summing the block triangle inequalities over $F$ and taking the supremum proves $\|x+y\|_V\leq\|x\|_V+\|y\|_V$; homogeneity follows in the same way. These estimates prove that the set on which the norm is finite is a vector space. If $i\in I_k$, the singleton $F=\{k\}$ and \eqref{eq:variablecoord} give
	\begin{equation}\label{eq:variablepoint}
		|x_i|\leq N_{1,k}(x)\leq\|x\|_V.
	\end{equation}
	Thus the norm separates points. A set $F$ contributes either zero or $1/\phi(|F|)\leq1$ to the norm of $e_i$, and the singleton containing its block gives equality. Hence $\|e_i\|_V=1$.
	
	We next prove lower semicontinuity under coordinatewise convergence. Suppose $x^{(s)}\to x$ coordinatewise and put $L=\liminf_sN_{m,k}(x^{(s)})$. The claim is immediate if $L=\infty$. Otherwise choose any $\lambda>L$ and a subsequence $s_r$ with $N_{m,k}(x^{(s_r)})<\lambda$. Admissibility and Fatou's lemma for nonnegative series imply
	\begin{align*}
		\sum_{i\in I_k}\left(\frac{|x_i|}{\lambda}\right)^{q_{m,k,i}}
		&=\sum_{i\in I_k}\lim_{r\to\infty}
		\left(\frac{|x_i^{(s_r)}|}{\lambda}\right)^{q_{m,k,i}}\\
		&\leq\liminf_{r\to\infty}\sum_{i\in I_k}
		\left(\frac{|x_i^{(s_r)}|}{\lambda}\right)^{q_{m,k,i}}\leq1.
	\end{align*}
	Continuity of each scalar power is valid because its exponent is finite; no uniform bound on the exponents is needed. Thus $N_{m,k}(x)\leq\lambda$ for every $\lambda>L$, proving
	\begin{equation}\label{eq:variablefatou}
		N_{m,k}(x)\leq\liminf_sN_{m,k}(x^{(s)}).
	\end{equation}
	
	Let now $(x^{(r)})$ be norm Cauchy. By \eqref{eq:variablepoint}, every scalar coordinate is Cauchy; denote its limit by $x_i$. Given $\varepsilon>0$, choose $r_0$ so that $\|x^{(r)}-x^{(s)}\|_V\leq\varepsilon$ for $r,s\geq r_0$. Fix $r\geq r_0$ and a finite $F$ of size $m$. Applying \eqref{eq:variablefatou} to each difference and then the finite-sum liminf inequality gives
	\begin{align*}
		\sum_{k\in F}N_{m,k}(x^{(r)}-x)
		&\leq\sum_{k\in F}\liminf_{s\to\infty}N_{m,k}(x^{(r)}-x^{(s)})\\
		&\leq\liminf_{s\to\infty}\sum_{k\in F}N_{m,k}(x^{(r)}-x^{(s)})
		\leq\varepsilon\phi(m).
	\end{align*}
	Divide by $\phi(m)$ and take the supremum over $F$. We obtain $\|x^{(r)}-x\|_V\leq\varepsilon$. In particular $x^{(r)}-x\in V_\phi$; since this is a vector space, $x\in V_\phi$, and the same estimate proves norm convergence. This establishes completeness.
	
	The coordinate functionals satisfy $|f_k(x)|\leq\|x\|_V$ and $f_k(e_{i_k})=1$, so $\|f_k\|=1$. For distinct $k_1,\ldots,k_m$ and $|\theta_j|=1$, use the block expressions with parameter $m$ to obtain
	\[
	\left|\sum_{j=1}^m\theta_j f_{k_j}(x)\right|
	\leq\sum_{j=1}^m|x_{i_{k_j}}|
	\leq\sum_{j=1}^mN_{m,k_j}(x)\leq\phi(m)\|x\|_V.
	\]
	Since $\phi(m)/m\to0$, \Cref{lem:weak} proves weak nullity and hence normality.
	
	Fix a subsequence $(f_{k_j})$ and define $z_{i_{k_j}}=d_j$, with all other coordinates zero. Every occupied block has just one nonzero coordinate, so \eqref{eq:variablecoord} gives $N_{m,k_j}(z)=d_j$ for every $m$, independently of all exponents. If $|F|=m$ and the occupied blocks it meets have ranks $j_1<\cdots<j_r$, then $r\leq m$, $j_\ell\geq\ell$, and
	\[
	\sum_{k\in F}N_{m,k}(z)=\sum_{\ell=1}^r d_{j_\ell}
	\leq\sum_{\ell=1}^r d_\ell\leq\sum_{\ell=1}^m d_\ell=\phi(m).
	\]
	The choice $F=\{k_1,\ldots,k_m\}$ gives equality; hence $\|z\|_V=1$. Put $v_m=\phi(m)^{-1}\sum_{j=1}^mf_{k_j}$. The signed-sum estimate gives $\|v_m\|\leq1$, while $v_m(z)=\phi(m)^{-1}\sum_{j=1}^md_j=1$. For every $x$ with $\sum_j|f_{k_j}(x)|<\infty$,
	\[
	|v_m(x)|\leq\frac{\sum_{j=1}^\infty|f_{k_j}(x)|}{\phi(m)}\longrightarrow0,
	\qquad \|z-x\|_V\geq|1-v_m(x)|\longrightarrow1.
	\]
	The distance is at least one and at most $\|z\|_V=1$, because the domain contains zero.
	
	Finally, for $g_k=\omega_kf_k$ with $|\omega_k|=1$, the norms and summability domains are unchanged, and $|\Phi(g_k)|=|\Phi(f_k)|\to0$ for every bidual functional. The same exact evaluations are obtained by taking $z_{i_{k_j}}=\overline{\omega_{k_j}}d_j$. This proves the statement about rotations.
\end{proof}
This proposition does not assert that arbitrary outer exponents $a_m$ and weights $b_m$ produce counterexamples. It gives the explicit choice $a_m=1$, $b_m=1/\phi(m)$, while allowing unrestricted variation of the inner exponents.

\section{Large and closed linear families of sequences}
Let $\ell_\infty(E^*)$ be the Banach space of bounded sequences in $E^*$, with norm $\|(h_n)\|_\infty=\sup_n\|h_n\|$. Let $\Wcal(E)$ be its closed subspace of weakly null sequences. To check closedness, suppose $h^{(r)}\in\Wcal(E)$ converges to $h$ in the supremum norm. For fixed $\Phi\in E^{**}$ and $r$,
\[
|\Phi(h_n)|\leq\|\Phi\|\sup_j\|h_j-h_j^{(r)}\|+|\Phi(h_n^{(r)})|.
\]
Take $\limsup_n$, using weak nullity of $h^{(r)}$, and then let $r\to\infty$. The result is $\Phi(h_n)\to0$, as required.

Define $\Bcal(E)\subset\Wcal(E)$ by requiring
\[
0<\inf_n\|h_n\|\leq\sup_n\|h_n\|<\infty
\]
and that the normalized sequence $(h_n/\|h_n\|)$ have no strongly normal subsequence. A sequence satisfying the displayed two-sided bound is, by definition,
\emph{seminormalized}. More generally, if $0<a\leq|c_n|\leq b<\infty$, then for every $x$ and every $B$,
\[
a\sum_{n\in B}|h_n(x)|\leq\sum_{n\in B}|c_nh_n(x)|
\leq b\sum_{n\in B}|h_n(x)|,
\]
where inequalities also hold for infinite series by passage from finite sums. Thus multiplication by such scalars does not change any summability domain. This applies to normalization of every seminormalized bounded sequence.

A subset $A$ of a Banach space is \emph{spaceable} if $A\cup\{0\}$ contains a closed infinite-dimensional linear subspace. The normalization requirement in the definition of normal sequences prevents the normalized sequences themselves from containing a nonzero linear subspace; $\Bcal(E)$ is the appropriate set for this terminology.

\begin{theorem}\label{thm:spaceability}
	For every nonzero Banach space $H$, the set $\Bcal(M_\phi(H))\cup\{0\}$ contains a closed subspace isometric to $H^*$. Consequently it is spaceable whenever $H$ is infinite-dimensional.
\end{theorem}
\begin{proof}
	For $h\in H^*$ define $Th=(f_n^h)_n$ by $f_n^h(x)=h(x_n)$. Linearity in $h$ is immediate. Since $\|x_n\|\leq\|x\|_\phi$, we have $\|f_n^h\|\leq\|h\|$. Conversely, every $y\in H$ can be placed in block $n$ with all other blocks zero, producing a vector of norm $\|y\|$. Taking the supremum of $|h(y)|$ over the unit ball of $H$ gives $\|f_n^h\|\geq\|h\|$. Therefore
	\[
	\|Th\|_\infty=\sup_n\|f_n^h\|=\|h\|.
	\]
	This makes $T$ a linear isometry. If $Th_r$ converges, then $\|h_r-h_s\|=\|Th_r-Th_s\|_\infty\to0$, so completeness of $H^*$ gives $h_r\to h$ and $Th_r\to Th$. Thus the range is closed. For $h\neq0$, the normalized terms are the block functionals corresponding to $h/\|h\|$, so \Cref{thm:block} proves weak nullity and excludes all strongly normal subsequences. Their original norms are all the positive number $\|h\|$, which proves $Th\in\Bcal(M_\phi(H))$. When $H$ is infinite-dimensional, so is $H^*$, and the range witnesses spaceability.
\end{proof}

\begin{proposition}[Independent block choices]\label{prop:product}
	For $X=M_\phi(H)$, the map
	\[
	(\xi_n)\in(S_{H^*})^{\N}\longmapsto (x\mapsto\xi_n(x_n))_n
	\]
	is an isometric embedding for the supremum metrics. Every sequence in its image is normalized, weakly null, and has no strongly normal subsequence. If $H\neq\{0\}$, the image contains a family of cardinality $\cc$ whose members are pairwise at distance two.
\end{proposition}
\begin{proof}
	Let $f_n(x)=\xi_n(x_n)$ and $g_n(x)=\zeta_n(x_n)$. The coordinate estimate gives $\|f_n-g_n\|\leq\|\xi_n-\zeta_n\|$. Testing on vectors supported only in block $n$ yields the reverse inequality, even if the dual norm is not attained, by taking the supremum over the block unit ball. Hence
	\[
	\sup_n\|f_n-g_n\|=\sup_n\|\xi_n-\zeta_n\|.
	\]
	All the claimed sequence properties follow from \Cref{thm:block}. Finally fix $\xi\in S_{H^*}$ and take $\xi_n=\varepsilon_n\xi$ for every sign sequence $(\varepsilon_n)\in\{-1,1\}^\N$. There are $2^{\aleph_0}=\cc$ choices. Different choices differ at some coordinate by $2\xi$, so their supremum distance is exactly two.
\end{proof}
In particular, taking $H=\ell_1(\Lambda)$ gives a closed linear family isometric to $\ell_\infty(\Lambda)$, for any infinite set $\Lambda$. For $H=\ell_2$, arbitrary Hilbert directions may be chosen independently in every block. No summability or convergence is imposed on the choices.

\section{A weighted atomic construction}
For any set $\Gamma$, $\ell_1(\Gamma)$ consists of scalar families $x$ with $\sum_{\gamma\in\Gamma}|x(\gamma)|<\infty$, where the sum is the supremum over finite subsets. Such families have countable support. Its dual is isometrically $\ell_\infty(\Gamma)$ under the bilinear pairing $f(x)=\sum_\gamma x(\gamma)f(\gamma)$.

\begin{theorem}\label{thm:atomic}
	Let $\phi$ be admissible, let $\Gamma_0=\G$, and let $E=\ell_1(\Gamma_0)$. For $A=\{a_1<a_2<\cdots\}$ define
	\[
	f_n(A)=\begin{cases}d_j,&n=a_j,\\0,&n\notin A.\end{cases}
	\]
	Then $(f_n)\subset S_{E^*}$ is weakly null and
	\[
	\dist(e_B,D_B(f))=1\qquad(B\in\Gamma_0).
	\]
	The same conclusion holds in $\ell_1(\Gamma)^*$ whenever $|\Gamma|\geq\cc$, by extending the coefficients by zero along an injection $\Gamma_0\to\Gamma$.
\end{theorem}
\begin{proof}
	The coefficients lie in $[0,1]$, and $f_n(A)=d_1=1$ whenever $\min A=n$; hence $\|f_n\|=1$. For distinct $n_1,\ldots,n_m$, their intersections with $A$ have increasing ranks $r_1<\cdots<r_q$, with $q\leq m$ and $r_j\geq j$. Thus
	\[
	\sum_{j=1}^{m}|f_{n_j}(A)|=\sum_{j=1}^{q}d_{r_j}
	\leq\sum_{j=1}^{q}d_j\leq\phi(m).
	\]
	This gives the signed-sum bound of \Cref{lem:weak}, so $(f_n)$ is weakly null.
	
	For $B=\{b_j\}$, let $S_m=\sum_{j\leq m}f_{b_j}$. The bound just proved and evaluation at $e_B$ give
	\[
	\|S_m\|=S_m(e_B)=\phi(m).
	\]
	Now $v_m=S_m/\phi(m)$ has norm one, coefficient maximum $1/\phi(m)\to0$, and $v_m(e_B)=1$. Apply \Cref{lem:obstruction} to the subsequence. The distance is at most one because $0\in D_B(f)$.
	
	Extension by zero preserves the norm and all signed-sum estimates. The same witness in the enlarged coordinate set proves the last assertion.
\end{proof}
Taking $d_j=1/j$, so that $\phi(m)=\sum_{j\leq m}1/j$, recovers \cite[Proposition~2.1]{Kakol}. The signed-sum proof above also works for $d_j=\log2/\log(j+1)$, which lies in no finite $\ell_q$; no factorization through a fixed $\ell_q$ is needed.

\subsection{An exact criterion at every finite exponent}
The equal-coefficient combinations used above give a useful sufficient criterion. For atomic sequences, coefficients adapted to the summability exponent yield a necessary and sufficient criterion, including the critical exponent. In the following theorem the increments need not have divergent sum.

\begin{theorem}[Exact atomic summability criterion]\label{thm:atomicexact}
	Let $d=(d_j)_{j\geq1}$ satisfy
	\[
	1=d_1\geq d_2\geq\cdots>0,\qquad d_j\longrightarrow0.
	\]
	Put $\Gamma_0=[\N]^\infty$ and $X=\ell_1(\Gamma_0)$. For $A=\{a_1<a_2<\cdots\}$, define $f_n(A)=d_j$ if $n=a_j$, and $f_n(A)=0$ otherwise. Then $(f_n)\subset S_{X^*}$ is weakly null. For every $1\leq q<\infty$ and every $B\in[\N]^\infty$,
	\begin{equation}\label{eq:atomicdichotomy}
		\begin{cases}
			D_{B,q}(f)=X,&d\in\ell_q,\\
			\dist(e_B,D_{B,q}(f))=1,&d\notin\ell_q.
		\end{cases}
	\end{equation}
	Here $e_B\in X$ is the unit vector with value one at the index $B$ and zero at every other index. In particular the following conditions are equivalent: $d\in\ell_q$; $(f_n)$ is weak-star $q$-summable; $(f_n)$ is strongly $q$-normal; some subsequence of $(f_n)$ is strongly $q$-normal.
	
	For any nonempty set $I\subset[1,\infty)$ consisting of finite exponents with $d\notin\ell_q$ for every $q\in I$, one also has
	\begin{equation}\label{eq:atomicunion}
		\dist\left(e_B,\bigcup_{q\in I}D_{B,q}(f)\right)=1.
	\end{equation}
	All these assertions hold after extension by zero to $\ell_1(\Gamma)$ whenever $|\Gamma|\geq\cc$.
\end{theorem}
\begin{proof}
	Each coefficient lies in $[0,1]$, and $f_n(A)=1$ for any $A$ with $\min A=n$, so $\|f_n\|=1$. Set $\phi(m)=\sum_{j=1}^m d_j$. For $m$ distinct indices $n_1,\ldots,n_m$, their intersection with an atom $A$ has increasing ranks $r_1<\cdots<r_s$ in $A$, with $s\leq m$ and $r_j\geq j$. Therefore
	\[
	\sum_{j=1}^m|f_{n_j}(A)|
	=\sum_{j=1}^s d_{r_j}\leq\sum_{j=1}^s d_j\leq\phi(m).
	\]
	Taking the supremum over $A$ bounds every signed sum on these indices by $\phi(m)$. Given $\varepsilon>0$, choose $J$ with $d_j<\varepsilon$ for $j>J$. For $m>J$,
	\[
	0\leq\frac{\phi(m)}m
	\leq\frac{\sum_{j=1}^Jd_j}{m}+\varepsilon.
	\]
	First letting $m\to\infty$ and then $\varepsilon\downarrow0$ proves $\phi(m)/m\to0$. Thus \Cref{lem:weak} proves weak nullity, even when $\sum_jd_j<\infty$.
	
	Suppose first that $d\in\ell_q$. For each $A$, the scalar sequence $(f_n(A))_n$ consists of the entries of $d$ placed on $A$, with zeros elsewhere, so its $\ell_q$ norm equals $\|d\|_q$. For $x$ with finite support in $\Gamma_0$, Minkowski's inequality gives
	\[
	\left\|(f_n(x))_n\right\|_q
	=\left\|\sum_{A\in\operatorname{supp}x}x(A)(f_n(A))_n\right\|_q
	\leq\sum_A|x(A)|\|d\|_q
	=\|d\|_q\|x\|_1.
	\]
	Finite support vectors are dense in $X$, and $\ell_q$ is complete. Consequently this linear map extends to a bounded operator $T_q:X\to\ell_q$. If $x_k\to x$ are finite support approximations, then $T_qx_k\to T_qx$ in $\ell_q$, hence at each coordinate; also $f_n(x_k)\to f_n(x)$ since $f_n$ is continuous. Thus $(T_qx)_n=f_n(x)$ for every $n$. This proves $D_{\N,q}(f)=X$, and restriction of an $\ell_q$ sequence to $B$ proves $D_{B,q}(f)=X$. In fact $\|T_q\|=\|d\|_q$, since testing on any $e_A$ gives the reverse bound.
	
	Now suppose $d\notin\ell_q$. Fix $B=\{b_1<b_2<\cdots\}$, and define
	\[
	S_m=\sum_{j=1}^m d_j^q\longrightarrow\infty,\qquad
	v_m=\frac1{S_m}\sum_{j=1}^m d_j^{q-1}f_{b_j}.
	\]
	For $q=1$ the factors $d_j^{q-1}$ are one. To estimate the norm, write
	\[
	A\cap\{b_1,\ldots,b_m\}
	=\{b_{j_1},\ldots,b_{j_s}\},\qquad j_1<\cdots<j_s,
	\]
	and let $k_\ell$ be the rank of $b_{j_\ell}$ in $A$. Both increasing lists satisfy $j_\ell\geq\ell$ and $k_\ell\geq\ell$. Monotonicity of $d$ and $q-1\geq0$ imply
	\[
	0\leq\sum_{j=1}^m d_j^{q-1}f_{b_j}(A)
	=\sum_{\ell=1}^s d_{j_\ell}^{q-1}d_{k_\ell}
	\leq\sum_{\ell=1}^s d_\ell^q
	\leq S_m.
	\]
	Thus $\|v_m\|\leq1$. At the distinguished unit vector,
	\[
	v_m(e_B)=S_m^{-1}\sum_{j=1}^m d_j^q=1,
	\]
	so $\|v_m\|=1$. If $q>1$, its conjugate exponent is $q'=q/(q-1)$, and the coefficient row has norm
	\[
	\left(\sum_{j=1}^m
	\left(\frac{d_j^{q-1}}{S_m}\right)^{q'}\right)^{1/q'}
	=\frac{\left(\sum_{j=1}^m d_j^q\right)^{1/q'}}{S_m}
	=S_m^{1/q'-1}=S_m^{-1/q}\longrightarrow0.
	\]
	If $q=1$, its coefficient maximum is $S_m^{-1}$, with the same limit. For $x\in D_{B,q}(f)$, H\"older's inequality therefore gives
	\[
	|v_m(x)|\leq S_m^{-1/q}
	\left(\sum_{j=1}^\infty|f_{b_j}(x)|^q\right)^{1/q}
	\longrightarrow0.
	\]
	Since $\|v_m\|=1$, we conclude
	\[
	\|e_B-x\|_1\geq|v_m(e_B-x)|\longrightarrow1.
	\]
	This proves the lower distance bound. The upper bound follows from $0\in D_{B,q}(f)$ and $\|e_B\|_1=1$, establishing \eqref{eq:atomicdichotomy}. The four equivalent conditions now follow from that dichotomy and the definitions.
	
	For \eqref{eq:atomicunion}, every $x$ in the union belongs to some $D_{B,q}(f)$ with $q\in I$, so the distance estimate just proved gives $\|e_B-x\|_1\geq1$. The union contains zero, proving equality. Although the combinations $v_m$ may depend on $q$, their unit witness $e_B$ does not; no interchange of limits or uniformity in $q$ is needed.
	
	Finally inject $\Gamma_0$ into $\Gamma$ and extend each $f_n$ by zero. Norms and signed-sum bounds are unchanged. In the summable case the coordinate restriction $\ell_1(\Gamma)\to\ell_1(\Gamma_0)$ followed by $T_q$ gives the required bounded analysis operator. In the nonsummable case the same combinations and the corresponding unit vector give the distance-one estimate on the enlarged space.
\end{proof}

\subsection{Prescribed critical exponents}
For a normalized sequence $f$, define its set of strong-normality exponents by
\[
\mathcal E(f)=\{q\in[1,\infty):D_q(f)\text{ is norm dense}\}.
\]
Only finite real exponents occur in this notation. The inclusions of the summability domains show that $\mathcal E(f)$ is upward closed: if $q\in\mathcal E(f)$ and $r\geq q$, then $r\in\mathcal E(f)$. Thus, when nonempty, it is an interval with a possibly included left endpoint. In the atomic construction,
\[
\mathcal E(f)=\{q\in[1,\infty):d\in\ell_q\},
\]
and every subsequence has exactly the same set of exponents, by \Cref{thm:atomicexact}. We call the infimum of a nonempty such interval its \emph{critical exponent}; this notation and description assert no new standard terminology.

\begin{corollary}[An included critical exponent]\label{cor:criticalincluded}
	For every $1<p<\infty$, the atomic construction admits the choice
	\[
	d_j=\frac{(\log2)^{2/p}}
	{j^{1/p}(\log(j+1))^{2/p}}
	\in\ell_p\setminus\bigcup_{1\leq q<p}\ell_q.
	\]
	For this choice $\mathcal E(f)=[p,\infty)$. More precisely $D_{B,q}(f)=X$ for all $q\geq p$, whereas for every infinite $B$,
	\[
	\dist\left(e_B,\bigcup_{1\leq q<p}D_{B,q}(f)\right)=1.
	\]
\end{corollary}
\begin{proof}
	The logarithm is the natural logarithm. Both factors in the denominator increase, so $d$ is positive and decreasing, with $d_1=1$ and $d_j\to0$. Its $p$th powers are
	\[
	d_j^p=\frac{(\log2)^2}{j(\log(j+1))^2}.
	\]
	For $j\geq2$ this is at most $(\log2)^2/[j(\log j)^2]$. The positive function $t\mapsto1/[t(\log t)^2]$ is decreasing for $t\geq2$, and
	\[
	\int_2^\infty\frac{dt}{t(\log t)^2}
	=\left[-\frac1{\log t}\right]_2^\infty
	=\frac1{\log2}<\infty.
	\]
	Integral comparison proves $d\in\ell_p$.
	
	Fix $1\leq q<p$ and put $a=q/p<1$ and $\delta=(1-a)/2>0$. The limit
	$\log\log(j+1)/\log j\to0$ implies
	$2a\log\log(j+1)\leq\delta\log j$ for all sufficiently large $j$; exponentiating gives $(\log(j+1))^{2a}\leq j^\delta$. Hence, eventually,
	\[
	d_j^q=\frac{(\log2)^{2a}}{j^a(\log(j+1))^{2a}}
	\geq\frac{(\log2)^{2a}}{j^{a+\delta}}
	=\frac{(\log2)^{2a}}{j^{(1+a)/2}}.
	\]
	Since $(1+a)/2<1$, the last series diverges by integral comparison. Thus $d\notin\ell_q$. For $q\geq p$, the bounds $0<d_j\leq1$ give $d_j^q\leq d_j^p$, so $d\in\ell_q$. Apply \Cref{thm:atomicexact}, including its union assertion.
\end{proof}
At $p=1$ the union over $1\leq q<p$ is empty; it describes no failure of strong normality. Taking the same formula with $p=1$ gives $d\in\ell_1$ and $\mathcal E(f)=[1,\infty)$, with every finite-exponent domain equal to $X$. The distance assertion for a nonempty union is not claimed in this case.

\begin{corollary}[An excluded critical exponent]\label{cor:criticalexcluded}
	For every $1\leq p<\infty$, take $d_j=j^{-1/p}$. Then
	\[
	d\in\bigcap_{q>p}\ell_q\setminus\ell_p,\qquad
	\mathcal E(f)=(p,\infty).
	\]
	For every infinite $B$, one has $D_{B,q}(f)=X$ when $q>p$, and
	\[
	\dist\left(e_B,\bigcup_{1\leq q\leq p}D_{B,q}(f)\right)
	=\dist(e_B,D_{B,p}(f))=1.
	\]
\end{corollary}
\begin{proof}
	The sequence is positive and decreasing to zero with $d_1=1$. For each $q\geq1$,
	$\sum_jd_j^q=\sum_jj^{-q/p}$. If $q>p$, the integral
	\[
	\int_1^\infty t^{-q/p}\,dt=\frac1{q/p-1}
	\]
	is finite. If $q=p$, the partial integrals equal $\log R$ on $[1,R]$ and tend to infinity. If $q<p$, they equal
	$(R^{1-q/p}-1)/(1-q/p)$ and again tend to infinity. Integral comparison gives exactly the asserted membership in the sequence spaces. The conclusions follow from \Cref{thm:atomicexact}. Since the domains increase with their exponent and $p$ is included in the union, that union is $D_{B,p}(f)$.
\end{proof}
Thus the same underlying space $\ell_1([\N]^\infty)$ realizes either endpoint behavior at every prescribed critical exponent, as well as an empty set of exponents by taking $d_j=\log2/\log(j+1)$. In the latter case, for each $q\geq1$ one has $(\log(j+1))^q\leq j^{1/2}$ eventually, so $d_j^q\geq(\log2)^qj^{-1/2}$ and $d\notin\ell_q$. The union assertion of \Cref{thm:atomicexact} then gives distance one from the union of all finite-exponent domains. These statements concern the constructed sequence and all its subsequences, not every normal sequence in the dual. The original negative answer and the harmonic case remain attributed to \cite{Kakol}; no claim of bibliographic priority for the refinements is needed for their proofs.

\begin{theorem}[Atomic closed linear families]\label{thm:atomiclinear}
	Let $\Lambda$ be a nonempty set and let $E=\ell_1(\Gamma_0\times\Lambda)$. There is a linear isometry
	\[
	T:\ell_\infty(\Lambda)\longrightarrow\Wcal(E)
	\]
	whose nonzero range is contained in $\Bcal(E)$. For every infinite $\Gamma$ with $|\Gamma|\geq\cc$, the set $\Bcal(\ell_1(\Gamma))\cup\{0\}$ therefore contains a closed subspace isometric to $\ell_\infty(\Gamma)$.
\end{theorem}
\begin{proof}
	Use the coefficients of \Cref{thm:atomic} and define
	\[
	(Tg)_n(A,\lambda)=f_n(A)g(\lambda).
	\]
	For every $n$, $\|(Tg)_n\|=\|g\|_\infty$, since one may choose $\min A=n$ and take the supremum over $\lambda$. Thus $T$ is a linear isometry. The signed-sum estimate is $\|\sum_{j\leq m}\varepsilon_j(Tg)_{n_j}\|\leq\|g\|_\infty\phi(m)$, which proves weak nullity.
	
	Let $g\neq0$ and fix $B=\{b_j\}$. For any $\lambda$ with $g(\lambda)\neq0$, the normalized combinations
	\[
	v_m=\frac1{\|g\|_\infty\phi(m)}\sum_{j\leq m}(Tg)_{b_j}
	\]
	have norm at most one and evaluate at $e_{(B,\lambda)}$ to $g(\lambda)/\|g\|_\infty$. The coefficients tend to zero, so
	\[
	\dist(e_{(B,\lambda)},D_B(Tg))\geq
	\frac{|g(\lambda)|}{\|g\|_\infty}>0.
	\]
	Normalization of individual terms does not change this domain. This proves $Tg\in\Bcal(E)$. Finally, $|\Gamma_0|=\cc$ and $|\Gamma_0\times\Gamma|=|\Gamma|$ when $|\Gamma|\geq\cc$; reindex the coordinates.
\end{proof}

\begin{corollary}[Closed atomic families with prescribed exponent sets]\label{cor:atomicexactfamily}
	For any $d$ satisfying the hypotheses of \Cref{thm:atomicexact} and any nonempty set $\Lambda$, let $E=\ell_1(\Gamma_0\times\Lambda)$. The map
	\[
	T:\ell_\infty(\Lambda)\longrightarrow\Wcal(E),\qquad
	(Tg)_n(A,\lambda)=f_n(A)g(\lambda),
	\]
	is a linear isometry with closed range. For every nonzero $g$, the normalized sequence $h_n=(Tg)_n/\|g\|_\infty$ and each of its subsequences have exponent set $\{q\geq1:d\in\ell_q\}$. If $d\notin\ell_q$, then
	\[
	\dist(e_{(B,\lambda)},D_{B,q}(h))
	\geq\frac{|g(\lambda)|}{\|g\|_\infty}
	\qquad(B\in[\N]^\infty,\ \lambda\in\Lambda).
	\]
	The same inequality holds for the union over any nonempty set of exponents for which $d\notin\ell_q$.
\end{corollary}
\begin{proof}
	For each $n$, taking atoms with minimum $n$ gives $\|(Tg)_n\|=\|g\|_\infty$. Signed sums on $m$ indices have norm at most $\|g\|_\infty\sum_{j\leq m}d_j$, so the proof of \Cref{thm:atomicexact} gives weak nullity without requiring a divergent sum. The norm identity makes $T$ an isometry, and completeness of $\ell_\infty(\Lambda)$ makes its range closed.
	
	If $d\in\ell_q$, the scalar sequence $((Tg)_n(A,\lambda))_n$ has $\ell_q$ norm $|g(\lambda)|\|d\|_q$. Applying Minkowski to finite support vectors and then extending by density, exactly as in \Cref{thm:atomicexact}, yields
	\[
	\|((Tg)_n(x))_n\|_q
	\leq\|g\|_\infty\|d\|_q\|x\|_1.
	\]
	All corresponding subsequence domains are therefore $E$.
	If $d\notin\ell_q$, set $S_m=\sum_{j\leq m}d_j^q$ and
	$w_m=S_m^{-1}\sum_{j\leq m}d_j^{q-1}h_{b_j}$.
	The rank estimate in \Cref{thm:atomicexact}, multiplied by
	$|g(\lambda)|/\|g\|_\infty\leq1$, gives $\|w_m\|\leq1$, while
	\[
	w_m(e_{(B,\lambda)})=\frac{g(\lambda)}{\|g\|_\infty}.
	\]
	The coefficient norms tend to zero as computed there, so H\"older's inequality gives $w_m(x)\to0$ for $x\in D_{B,q}(h)$. Taking limits in
	$\|e_{(B,\lambda)}-x\|\geq|w_m(e_{(B,\lambda)}-x)|$
	proves the asserted distance bound. For $g\neq0$ some $\lambda$ has nonzero value, proving non-density. The bound uses the same atom for every exponent, so it also holds on their union. No norm attainment of $g$ is assumed.
\end{proof}
In particular the weights of \Cref{cor:criticalincluded,cor:criticalexcluded} yield closed linear families whose normalized nonzero members all have the prescribed critical exponent and endpoint behavior. Linearity refers to the unnormalized range of $T$; normalization is applied only to its nonzero members.

\begin{corollary}\label{cor:maxfamily}
	If $|\Gamma|=\kappa\geq\cc$, then $\ell_1(\Gamma)^*$ contains $2^\kappa$ normalized weakly null sequences with no strongly normal subsequence, pairwise at distance two in the supremum metric on sequences. This is the maximal possible cardinality of a family of sequences in that dual.
\end{corollary}
\begin{proof}
	Use the reindexed map in \Cref{thm:atomiclinear} with all $g\in\{-1,1\}^\Gamma$. Each $g$ has norm one; any two different choices differ by two at some coordinate and by at most two everywhere. The isometry therefore yields $2^\kappa$ normalized sequences, pairwise at distance two, all having the asserted extraction failure. For the upper bound, $\{-1,1\}^\Gamma\subset\ell_\infty(\Gamma)\subset\K^\Gamma$ and
	\[
	2^\kappa\leq|\ell_\infty(\Gamma)|\leq\cc^\kappa
	=(2^{\aleph_0})^\kappa=2^{\aleph_0\cdot\kappa}=2^\kappa.
	\]
	Thus $|\ell_\infty(\Gamma)|=2^\kappa$. The set of all sequences in this dual has cardinality $(2^\kappa)^{\aleph_0}=2^{\kappa\cdot\aleph_0}=2^\kappa$, proving maximality of the cardinality just constructed.
\end{proof}

\section{Compact measure spaces and continuous representing functions}\label{sec:compactmeasure}
We now use spaces of measures with their usual total variation norm. The combinatorial conditions are imposed on a compact space, and the functionals are represented by continuous functions. This makes the position of the sequences inside the bidual explicit.

For a compact Hausdorff space $K$, let $C(K)$ denote the scalar continuous functions with uniform norm. Let $M(K)$ be the regular scalar Borel measures of finite total variation. For a Borel set $A$, the total variation is
\[
|\mu|(A)=\sup\left\{\sum_{j=1}^r|\mu(A_j)|:
A=\bigcup_{j=1}^r A_j,\quad A_j\text{ disjoint Borel sets}\right\}.
\]
Regularity means that, for every Borel set $A\subset K$,
\[
|\mu|(A)
=\sup\{|\mu|(C):C\subset A,\ C\text{ compact}\}
=\inf\{|\mu|(U):A\subset U,\ U\text{ open}\}.
\]
The Riesz representation theorem identifies $M(K)$ isometrically with
$C(K)^*$ by $\mu(u)=\int_Ku\,d\mu$, and $\|\mu\|=|\mu|(K)$; see
\cite[Chapters~2 and~6]{Rudin}. Thus $C(K)$ is a predual of $M(K)$ in the
sense fixed in the introduction, and $M(K)$ is Banach. For $t\in K$, the
Dirac measure $\delta_t$ is defined by $\delta_t(A)=\ind_A(t)$, satisfies
$\|\delta_t\|=1$, and integrates a continuous function to its value at $t$.

\subsection{The compact set and its subsequence witnesses}
For an admissible weight $\phi$, define
\begin{equation}\label{eq:compactset}
	K_\phi=\left\{t=(t_n)\in[0,1]^\N:
	\sum_{n\in F}t_n\leq\phi(|F|)
	\text{ for every finite nonempty }F\subset\N\right\}.
\end{equation}
We use the product topology, namely coordinatewise convergence on this cube.

\begin{proposition}\label{prop:compactgeometry}
	The set $K_\phi$ is compact and metrizable, and $|K_\phi|=\cc$. It contains $0$ and every coordinate vector $e_n$. For every $B=\{b_1<b_2<\cdots\}\in\G$, the point
	\begin{equation}\label{eq:compactwitness}
		t^B_{b_j}=d_j\quad(j\geq1),\qquad t^B_n=0\quad(n\notin B)
	\end{equation}
	belongs to $K_\phi$. Every $t\in K_\phi$ satisfies $t_n\to0$.
\end{proposition}
\begin{proof}
	The cube $[0,1]^\N$ is compact and its product topology is induced by the metric $d(s,t)=\sum_{n\geq1}2^{-n}|s_n-t_n|$. Indeed, metric convergence implies coordinatewise convergence since $|s_n-t_n|\leq2^nd(s,t)$. Conversely, split the series into finitely many coordinates and a tail bounded by $\sum_{n>N}2^{-n}=2^{-N}$ to deduce metric convergence from coordinatewise convergence. Compactness may be seen directly by the diagonal subsequence argument on the compact intervals $[0,1]$: successively select convergent subsequences at each coordinate and take the diagonal. Its coordinatewise limit lies in the cube, and metric convergence follows from the preceding estimate. Sequential compactness and compactness are equivalent for metric spaces.
	
	For each finite $F$, the function $t\mapsto\sum_{n\in F}t_n$ is continuous. Its sublevel set at $\phi(|F|)$ is closed. Thus $K_\phi$ is a closed subset of the compact metric cube. It contains zero, and $e_n\in K_\phi$ because every finite sum of its coordinates is at most $1\leq\phi(|F|)$.
	
	The numbers $d_j$ lie in $(0,1]$, so \eqref{eq:compactwitness} defines a point of the cube. For $|F|=m$, write $F\cap B=\{b_{r_1},\ldots,b_{r_q}\}$ with $r_1<\cdots<r_q$. Then $q\leq m$, $r_j\geq j$, and
	\[
	\sum_{n\in F}t^B_n=\sum_{j=1}^qd_{r_j}
	\leq\sum_{j=1}^qd_j\leq\sum_{j=1}^md_j=\phi(m).
	\]
	Hence $t^B\in K_\phi$. Since all $d_j$ are positive, its support is exactly $B$, and different $B$ give different points. Thus $|K_\phi|\geq|[\N]^\infty|=\cc$. The reverse inequality follows from $K_\phi\subset[0,1]^\N$ and $|[0,1]^\N|=\cc$.
	
	Finally, if some $t\in K_\phi$ did not tend to zero, there would be $\varepsilon>0$ and infinitely many indices with $t_n\geq\varepsilon$. Selecting any $m$ such indices in \eqref{eq:compactset} would give $m\varepsilon\leq\phi(m)$ for every $m$. This contradicts $\phi(m)/m\to0$.
\end{proof}

\subsection{A sequence in the canonical continuous-function predual}
\begin{theorem}\label{thm:compactmeasure}
	Let $X=M(K_\phi)=C(K_\phi)^*$. The continuous coordinate functions $u_n(t)=t_n$ define functionals
	\begin{equation}\label{eq:measurefunctionals}
		f_n(\mu)=\int_{K_\phi}t_n\,d\mu(t)
		\qquad(\mu\in X).
	\end{equation}
	Then $(f_n)\subset S_{X^*}$ is weakly null. For every $B\in\G$,
	\begin{equation}\label{eq:measuredistance}
		\dist(\delta_{t^B},D_B(f))=1.
	\end{equation}
	Thus no subsequence is strongly normal. The space $X$ is nonseparable, even though $K_\phi$ is compact metrizable. Each $f_n$ belongs to the canonical image of $C(K_\phi)$ in $C(K_\phi)^{**}=X^*$.
\end{theorem}
\begin{proof}
	Each coordinate projection $u_n$ is continuous in the product topology. Integration against $u_n$ is a continuous linear functional on $M(K_\phi)$, since
	\[
	|f_n(\mu)|\leq\int_{K_\phi}|t_n|\,d|\mu|(t)
	\leq|\mu|(K_\phi)=\|\mu\|.
	\]
	Thus $\|f_n\|\leq1$. On the other hand, $e_n\in K_\phi$ and $f_n(\delta_{e_n})=1$ with $\|\delta_{e_n}\|=1$. Therefore $\|f_n\|=1$.
	
	For distinct $n_1,\ldots,n_m$ and scalars $|\theta_j|=1$, the defining inequalities of the compact set give
	\begin{align*}
		\left|\sum_{j=1}^m\theta_j f_{n_j}(\mu)\right|
		&=\left|\int_{K_\phi}\sum_{j=1}^m\theta_j t_{n_j}\,d\mu(t)\right|\\
		&\leq\int_{K_\phi}\sum_{j=1}^m t_{n_j}\,d|\mu|(t)
		\leq\phi(m)\|\mu\|.
	\end{align*}
	Taking the supremum over the unit ball yields $\|\sum_{j=1}^m\theta_jf_{n_j}\|\leq\phi(m)$. The limit $\phi(m)/m\to0$ and \Cref{lem:weak} prove weak nullity. There is also a direct check of weak-star nullity: \Cref{prop:compactgeometry} gives $t_n\to0$ pointwise, while $0\leq t_n\leq1$ and $|\mu|$ is finite. Dominated convergence shows $\int t_n\,d|\mu|\to0$, and hence $f_n(\mu)\to0$.
	
	Fix $B=\{b_j\}$ and let $\mu_B=\delta_{t^B}$. Define $v_m=\phi(m)^{-1}\sum_{j=1}^mf_{b_j}$. The estimate above gives $\|v_m\|\leq1$, whereas
	\[
	v_m(\mu_B)=\frac1{\phi(m)}\sum_{j=1}^mt^B_{b_j}
	=\frac1{\phi(m)}\sum_{j=1}^md_j=1.
	\]
	In particular $\|v_m\|=1$. If $\mu\in D_B(f)$, then
	\[
	|v_m(\mu)|\leq\frac1{\phi(m)}\sum_{j=1}^\infty|f_{b_j}(\mu)|\longrightarrow0.
	\]
	It follows that $\|\mu_B-\mu\|\geq|v_m(\mu_B-\mu)|=|1-v_m(\mu)|\to1$. Taking the infimum over $\mu\in D_B(f)$ gives a lower bound of one. The reverse bound follows from $0\in D_B(f)$ and $\|\mu_B\|=1$.
	
	For distinct points $s,t\in K_\phi$, the triangle inequality gives $\|\delta_s-\delta_t\|\leq2$. The disjoint Borel sets $\{s\}$ and $\{t\}$ give the reverse bound through the definition of total variation, so equality holds. In particular the family $(\delta_{t^B})_{B\in\G}$ is uncountable and pairwise at distance two. A separable metric space cannot contain such a family: balls of radius less than one around its members are disjoint and each would contain a different point of a fixed countable dense set. Therefore $M(K_\phi)$ is nonseparable.
	
	Finally, the canonical embedding $J:C(K_\phi)\to C(K_\phi)^{**}$ is defined by $(Ju)(\mu)=\mu(u)=\int u\,d\mu$. Thus \eqref{eq:measurefunctionals} says exactly $f_n=Ju_n$.
\end{proof}

For the harmonic choice $d_j=1/j$ and $\phi(m)=H_m=\sum_{j=1}^m1/j$, the compact set is
\[
K_H=\left\{t\in[0,1]^\N:\sum_{n\in F}t_n\leq H_{|F|}
\text{ for every finite nonempty }F\right\},
\qquad t^B_{b_j}=\frac1j.
\]
The elementary integral comparisons $\log(m+1)\leq H_m\leq1+\log m$ prove both $H_m\to\infty$ and $H_m/m\to0$. Thus the bounded combinations are precisely the harmonic averages $H_m^{-1}\sum_{j=1}^mf_{b_j}$. Every other admissible weight from Section~3 gives a further concrete compact set by the same formula.

\begin{remark}[Relation to the atomic construction]\label{rem:atomicmeasure}
	The map $A\mapsto t^A$ is injective, and
	\[
	R:\ell_1([\N]^\infty)\longrightarrow M(K_\phi),
	\qquad Ra=\sum_{A\in[\N]^\infty}a(A)\delta_{t^A}
	\]
	is a linear isometry. The series has countable support and converges in variation norm because its tail norm is at most the corresponding $\ell_1$ tail. Its norm is exactly $\sum_A|a(A)|$: disjoint singleton sets yield every finite subsum as a lower bound for the variation. Moreover,
	\[
	f_n(Ra)=\sum_Aa(A)t^A_n.
	\]
	These are the coefficients of \Cref{thm:atomic}. The measure construction therefore retains that atomic pattern. Its additional feature is an explicit compact realization in which all the coefficient functions extend to continuous functions and all the functionals lie in the canonical predual image. We do not assert that the resulting measure spaces are pairwise nonisomorphic as the weight varies.
\end{remark}

\subsection{Closed linear families parametrized by continuous functions}
\begin{theorem}\label{thm:continuousfamilies}
	Let $L$ be a nonempty compact Hausdorff space and put $Y=M(K_\phi\times L)$. For $h\in C(L)$, define
	\[
	F_n^h(\mu)=\int_{K_\phi\times L}t_nh(s)\,d\mu(t,s),
	\qquad Th=(F_n^h)_{n\geq1}.
	\]
	Then $T:C(L)\to\Wcal(Y)$ is a linear isometry with closed range, and $Th\in\Bcal(Y)$ for every $h\neq0$. For every subsequence of $(F_n^h/\|h\|_\infty)$, its summability domain is at distance one from an explicitly given norm-one scalar multiple of a Dirac measure. In particular, if $L$ is infinite, this gives spaceability with a closed subspace isometric to $C(L)$.
\end{theorem}
\begin{proof}
	The function $(t,s)\mapsto t_nh(s)$ is continuous on the compact product. Its supremum norm is $\|h\|_\infty$: the upper bound follows from $t_n\leq1$, and the lower bound follows by taking $t=e_n$ and a point $s_0$ where $|h(s_0)|=\|h\|_\infty$. Integration and evaluation at $\delta_{(e_n,s_0)}$ therefore give
	\[
	\|F_n^h\|=\|h\|_\infty\quad(n\geq1),
	\qquad\|Th\|_{\ell_\infty(Y^*)}=\sup_n\|F_n^h\|=\|h\|_\infty.
	\]
	Linearity follows from linearity of the integrand in $h$. To check closedness explicitly, if $Th_r$ converges in the sequence norm, the isometry implies that $(h_r)$ is Cauchy in $C(L)$. It converges uniformly to some $h\in C(L)$, and the same norm identity gives $Th_r\to Th$. Thus the limit belongs to the range.
	
	For distinct $n_1,\ldots,n_m$ and $|\theta_j|=1$, we have
	\begin{align*}
		\left|\sum_{j=1}^m\theta_jF_{n_j}^h(\mu)\right|
		&\leq\int_{K_\phi\times L}|h(s)|\sum_{j=1}^mt_{n_j}\,d|\mu|(t,s)\\
		&\leq\|h\|_\infty\phi(m)\|\mu\|.
	\end{align*}
	Thus \Cref{lem:weak} applies, including trivially $h=0$, and $Th\in\Wcal(Y)$.
	
	For $h\neq0$, put $G_n^h=F_n^h/\|h\|_\infty$. Choose $s_0$ attaining the nonzero maximum modulus of $h$ and set $c=\overline{h(s_0)}/|h(s_0)|$ (the corresponding sign in the real case). For $B=\{b_j\}$, the measure $\nu_B=c\delta_{(t^B,s_0)}$ has norm one and
	\[
	G_{b_j}^h(\nu_B)=\frac{c\,h(s_0)}{\|h\|_\infty}t^B_{b_j}=d_j.
	\]
	Hence $w_m=\phi(m)^{-1}\sum_{j=1}^mG_{b_j}^h$ has norm at most one and $w_m(\nu_B)=1$. For $\mu\in D_B(G^h)$,
	\[
	|w_m(\mu)|\leq\frac{\sum_{j=1}^\infty|G_{b_j}^h(\mu)|}{\phi(m)}\longrightarrow0,
	\qquad\|\nu_B-\mu\|\geq|1-w_m(\mu)|\longrightarrow1.
	\]
	The distance is exactly one, as before. Since all $\|F_n^h\|=\|h\|_\infty>0$, this proves $Th\in\Bcal(Y)$. If $L$ is infinite, $C(L)$ is infinite-dimensional: for arbitrarily many distinct points, the separation properties of compact Hausdorff spaces give continuous functions with linearly independent restrictions to those points. Thus the closed range is infinite-dimensional.
\end{proof}

For $L=[0,1]$ this gives a closed linear family isometric to $C[0,1]$. More generally one may take any compact cube $L=[0,1]^\Lambda$. Its coordinate functions $h_\lambda(s)=s_\lambda$ have norm one, and $\|h_\lambda-h_\gamma\|_\infty=1$ for $\lambda\neq\gamma$, by setting the two coordinates to one and zero. Their images are therefore an explicitly separated family of $|\Lambda|$ normal extraction counterexamples in the same dual. The entire closed family $T(C(L))$ is available, not just these coordinate examples.

\section{Simultaneous obstruction at all finite exponents}\label{sec:allp}
For the equal-coefficient method across the block and measure models, the additional hypothesis on an admissible weight used below is
\begin{equation}\label{eq:allpweight}
	\frac{m^{1-1/p}}{\phi(m)}\longrightarrow0
	\qquad\text{for every }1\leq p<\infty.
\end{equation}
For a single exponent it suffices to impose only that instance of the condition. For example, $\phi(m)=m^\alpha$, $0<\alpha<1$, satisfies that instance whenever $p<1/(1-\alpha)$. No conclusion at the endpoint follows from this estimate alone. In the atomic model, however, \Cref{thm:atomicexact} replaces this sufficient condition by the exact requirement $d\notin\ell_p$, using coefficients adapted to $d$ and $p$. The theorem below records the explicit logarithmic example and the common equal-coefficient proof used to transfer the conclusion to the other models.

\begin{theorem}[One sequence for every finite exponent]\label{thm:allp}
	There is a normalized weakly null sequence $(f_n)$ in $\ell_1([\N]^\infty)^*$ such that, for every infinite $B\subset\N$,
	\begin{equation}\label{eq:allpdistance}
		\dist(e_B,D_{B,<\infty}(f))=1.
	\end{equation}
	In particular the same sequence has no strongly $p$-normal subsequence for any $1\leq p<\infty$. It can be chosen to be the atomic sequence of \Cref{thm:atomic} with
	\[
	d_j=\frac{\log2}{\log(j+1)},\qquad
	\phi(m)=\sum_{j=1}^m d_j.
	\]
	The conclusion holds on $\ell_1(\Gamma)$ for every $|\Gamma|\geq\cc$.
\end{theorem}
\begin{proof}
	The numbers $d_j$ are positive, decreasing to zero, and $d_1=1$. Moreover
	\[
	\phi(m)\geq\frac{m\log2}{\log(m+1)}\longrightarrow\infty,
	\qquad \frac{\phi(m)}m\longrightarrow0.
	\]
	The second limit follows by splitting the average of the null sequence $(d_j)$ into a fixed initial segment and a uniformly small tail. Thus $\phi$ is admissible, and for every finite $p$,
	\[
	0\leq\frac{m^{1-1/p}}{\phi(m)}
	\leq\frac{\log(m+1)}{(\log2)m^{1/p}}\longrightarrow0.
	\]
	Use the coefficients $f_n(A)=d_j$ when $n$ is the $j$th member of $A$, and zero otherwise. As proved in \Cref{thm:atomic}, their norms are one and all signed sums on $m$ distinct indices have norm at most $\phi(m)$. Since $\phi(m)/m\to0$, \Cref{lem:weak} proves weak nullity, which is stronger than normality.
	
	Fix $B=\{b_1<b_2<\cdots\}$. The functionals
	\[
	v_m=\frac1{\phi(m)}\sum_{j=1}^m f_{b_j}
	\]
	have norm one and $v_m(e_B)=1$. Their coefficient row, relative to this subsequence, has $\ell_{p'}$ norm $m^{1-1/p}/\phi(m)$, including $1/\phi(m)$ at $p=1$. By \Cref{lem:pobstruction}, its values tend to zero on the entire union $D_{B,<\infty}(f)$. Consequently, for every $x$ in that union,
	\[
	\|e_B-x\|_1\geq\lim_m|v_m(e_B-x)|=1.
	\]
	Zero belongs to the union and $\|e_B\|_1=1$, proving equality. Extension by zero to a larger coordinate set preserves the signed estimates, the unit norms, and the witness, exactly as in \Cref{thm:atomic}.
\end{proof}

\begin{proposition}[Why the new conclusion is stronger]\label{prop:harmonicp}
	For the atomic sequence associated with any admissible increments $d\in\ell_p$, one has $D_p(f)=\ell_1([\N]^\infty)$. In particular the harmonic choice $d_j=1/j$ has no strongly normal subsequence, but is itself weak-star $p$-summable, hence strongly $p$-normal, for every $p>1$.
\end{proposition}
\begin{proof}
	For every atom $A$, the sequence $(f_n(A))_n$ is a placement of the sequence $d$ on $A$, and has $\ell_p$ norm $\|d\|_p$. For finitely supported $x$, Minkowski's inequality gives
	\[
	\|(f_n(x))_n\|_p
	\leq\sum_A|x(A)|\|(f_n(A))_n\|_p
	=\|d\|_p\|x\|_1.
	\]
	Finite support vectors are dense in $\ell_1([\N]^\infty)$, so this map extends boundedly to that space with values in $\ell_p$. Continuity of each $f_n$ identifies the coordinates of the extension as $f_n(x)$. Thus $D_p(f)$ is the entire space, and so is every subsequence domain. The harmonic sequence belongs to $\ell_p$ precisely for $p>1$ among finite $p\geq1$, while its $p=1$ extraction failure follows from \Cref{thm:atomic}. Therefore failure at $p=1$ alone cannot imply the conclusion of \Cref{thm:allp}.
\end{proof}

\begin{theorem}[Extension to blocks and measures]\label{thm:allpmodels}
	Suppose the admissible weight satisfies \eqref{eq:allpweight}. Each of the normalized sequences in \Cref{thm:block,thm:compactmeasure} and in the variable-exponent construction of \Cref{sec:variable} satisfies
	\[
	\dist(z_B,D_{B,<\infty}(f))=1
	\quad(B\in[\N]^\infty),
	\]
	with the same unit witnesses $z_B$ constructed there. The normalized sequences in \Cref{thm:continuousfamilies} satisfy this assertion with the Dirac witnesses $\nu_B$. If \eqref{eq:allpweight} is assumed only at a fixed exponent $p$, the same statements hold with $D_{B,p}$ instead of the union.
\end{theorem}
\begin{proof}
	In each case the previous proof supplies $v_m=\phi(m)^{-1}\sum_{j\leq m}f_{b_j}$, with $\|v_m\|\leq1$ and $v_m(z_B)\to1$. In the block case the convergence follows from \eqref{eq:attainerror}, so norm attainment is unnecessary. In the variable-exponent and measure cases the evaluations equal one for every $m$. The coefficient norm is $m^{1-1/p}/\phi(m)$, independently of the model. Apply \Cref{lem:pobstruction}; zero in the domain gives the opposite distance bound. For continuous families use the normalized $G_n^h$ and the witness $\nu_B$ in the proof of \Cref{thm:continuousfamilies}. Their combinations have exactly the same bounds. The single-exponent assertion uses the single-exponent part of the lemma.
\end{proof}

Define $\mathcal B_{\mathrm{all}}(E)$ to consist of the seminormalized weakly null sequences $h=(h_n)$ such that $D_{B,<\infty}(h)$ is not dense for every infinite $B$. Seminormalized means $0<\inf_n\|h_n\|\leq\sup_n\|h_n\|<\infty$. Normalizing such a sequence changes none of these domains: multiplication by scalars bounded above and away from zero preserves membership in every $\ell_p$. Thus $\mathcal B_{\mathrm{all}}(E)\subset\Bcal(E)$. The subscript refers only to all finite exponents.

\begin{corollary}[Closed linear families for all finite exponents]\label{cor:allpfamilies}
	Under \eqref{eq:allpweight}, the closed isometric copies of $H^*$, $\ell_\infty(\Lambda)$, and $C(L)$ in \Cref{thm:spaceability,thm:atomiclinear,thm:continuousfamilies}, respectively, have their nonzero elements in $\mathcal B_{\mathrm{all}}$ of the respective underlying spaces. In particular, for $|\Gamma|=\kappa\geq\cc$, there is a closed copy of $\ell_\infty(\Gamma)$ in $\mathcal B_{\mathrm{all}}(\ell_1(\Gamma))\cup\{0\}$, and there are $2^\kappa$ normalized examples pairwise at distance two.
\end{corollary}
\begin{proof}
	The isometries, closedness, term norms, and weak nullity were proved in the cited results. For $H^*$ and $C(L)$, \Cref{thm:allpmodels} gives the required non-density for every nonzero parameter. For an atomic parameter $g\neq0$, choose $\lambda$ with $g(\lambda)\neq0$. The combinations in \Cref{thm:atomiclinear} have norm at most one and value $g(\lambda)/\|g\|_\infty$ at $e_{(B,\lambda)}$. Their coefficient norms tend to zero for every conjugate exponent by \eqref{eq:allpweight}. Hence
	\[
	\dist(e_{(B,\lambda)},D_{B,<\infty}(Tg))
	\geq |g(\lambda)|/\|g\|_\infty>0.
	\]
	This does not require $g$ to attain its norm. The cardinal identification in \Cref{thm:atomiclinear} gives the stated copy. Finally the $2^\kappa$ sign functions in $\{-1,1\}^\Gamma$ have norm one and pairwise distance two. Their images under the isometry are normalized sequences and have these same distances.
\end{proof}

\section{Compact combinatorial families and higher-order Schreier spaces}\label{sec:combinatorial}
This section gives a mechanism which is independent of the concave-weight construction.  The obstruction is now the gap between a separable combinatorial space and its unrestricted bidual.  The argument applies simultaneously to all compact hereditary families which are sufficiently large, and hence to every higher-order Schreier family.

We write $[\N]^{<\infty}$ for the family of all finite subsets of $\N$;
as before, $[\N]^\infty$ denotes the family of all infinite subsets.  The
canonical unit vectors are denoted by $(e_n)$, and $(e_n^*)$ denotes the
corresponding coordinate functionals whenever these are continuous.
We identify a finite subset of $\N$ with its characteristic function in $\{0,1\}^{\N}$.  Thus compactness of a family of finite sets always refers to the product topology inherited from $\{0,1\}^{\N}$.

\begin{definition}\label{def:large-family}
	A family $\mathcal F\subset[\N]^{<\infty}$ is called \emph{combinatorial} if it contains every singleton and is hereditary, that is,
	\[
	G\subset F\in\mathcal F\quad\Longrightarrow\quad G\in\mathcal F.
	\]
	We call $\mathcal F$ \emph{large} if, for every $M\in[\N]^\infty$ and every $k\in\N$, there is $F\in\mathcal F$ such that
	\[
	F\subset M,
	\qquad |F|=k.
	\]
	For a hereditary family it is equivalent to ask only for $|F|\geq k$.
\end{definition}

Let $1\leq p<\infty$ and let $\mathcal F$ be combinatorial.  For $x=(x_n)\in\K^{\N}$ put
\begin{equation}\label{eq:comb-norm}
	\|x\|_{\mathcal F,p}
	:=\sup_{F\in\mathcal F}
	\left(\sum_{n\in F}|x_n|^p\right)^{1/p},
\end{equation}
and define
\begin{equation}\label{eq:comb-spaces}
	X_{\mathcal F,p}
	:=\overline{c_{00}}^{\|\cdot\|_{\mathcal F,p}},
	\qquad
	Z_{\mathcal F,p}
	:=\{x\in\K^{\N}:\|x\|_{\mathcal F,p}<\infty\}.
\end{equation}
The first space is separable, and the second is the unrestricted version of
the same norm.  Coordinate projections
\[
(P_Ax)_n=\mathbf1_A(n)x_n
\qquad(A\subset\N)
\]
are contractive on both spaces because $F\cap A\in\mathcal F$ whenever $F\in\mathcal F$.
For infinite $A$, this definition is coordinatewise: it does not assert
norm convergence of the coordinate series in the unrestricted space.
We abbreviate $P_{\{1,\ldots,N\}}$ by $P_N$, and its adjoint acts by
$P_N^*x^*=x^*\circ P_N$. Notice also that
\begin{equation}\label{eq:comb-partial}
	\|x\|_{\mathcal F,p}
	=\sup_{N\in\N}\left\|\sum_{n=1}^N x_ne_n\right\|_{\mathcal F,p}
	\qquad(x\in Z_{\mathcal F,p}),
\end{equation}
since every $F\in\mathcal F$ is finite.

We recall the basis terminology used below.  A sequence $(e_n)$ in a Banach
space $X$ is a \emph{Schauder basis} if every $x\in X$ has a unique norm
convergent expansion $x=\sum_{n=1}^\infty a_ne_n$; the maps
$e_n^*(x)=a_n$ are its biorthogonal coefficient functionals.  It is
\emph{$1$-unconditional} if, for every finitely supported scalar sequence
$(a_n)$ and every choice $|\theta_n|=1$,
\[
\left\|\sum_n\theta_na_ne_n\right\|=\left\|\sum_na_ne_n\right\|.
\]
In particular, all coordinate projections are contractive.  A Schauder basis is
\emph{shrinking} if its biorthogonal functionals $(e_n^*)$ form a Schauder
basis of $X^*$.  It is \emph{boundedly complete} if
\[
\sup_N\left\|\sum_{n=1}^Na_ne_n\right\|<\infty
\quad\Longrightarrow\quad
\sum_{n=1}^\infty a_ne_n\text{ converges in }X.
\]
A Banach space is \emph{$c_0$-saturated} if every infinite-dimensional closed
subspace contains a further closed subspace isomorphic to $c_0$.  Finally,
$X_{\mathcal F,p}$ is called the \emph{$p$-convexification} of
$X_{\mathcal F,1}$ because the finite-set sums defining the original norm
are replaced by their $\ell_p$ counterparts as in
\eqref{eq:comb-norm}.
The norm in \eqref{eq:comb-norm} is invariant under coordinatewise changes of
phase, so the canonical basis of $X_{\mathcal F,p}$ is $1$-unconditional;
the coordinate projections are contractive as already observed.

We recall the structural fact needed below.  For compact combinatorial families, the canonical basis of $X_{\mathcal F,1}$ is shrinking and the space is $c_0$-saturated; for $1<p<\infty$, the canonical basis of the $p$-convexification $X_{\mathcal F,p}$ is again shrinking and, when $\mathcal F$ is compact, is not boundedly complete.  These standard facts are discussed, in particular, in \cite{Fakhoury}; see also the classical Schreier case in \cite{BirdLaustsen}.  In the case $p=1$, $c_0$-saturation implies nonreflexivity, and a shrinking basis in a nonreflexive space cannot be boundedly complete.  Thus, for every compact combinatorial $\mathcal F$ and every $1\leq p<\infty$, the canonical basis is shrinking but not boundedly complete.

\begin{proposition}[The unrestricted space as the bidual]\label{prop:comb-bidual}
	Let $\mathcal F$ be a compact combinatorial family and let $1\leq p<\infty$.  Then the natural coefficient identification gives an isometric isomorphism
	\[
	Z_{\mathcal F,p}\cong X_{\mathcal F,p}^{**}.
	\]
	Under this identification, $X_{\mathcal F,p}$ is the canonical image of $X_{\mathcal F,p}$ in its bidual, and
	\[
	X_{\mathcal F,p}\subsetneq Z_{\mathcal F,p}.
	\]
\end{proposition}

\begin{proof}
	Write $X=X_{\mathcal F,p}$.  Since the canonical basis $(e_n)$ is shrinking, $(e_n^*)$ is a Schauder basis of $X^*$.  Let $a=(a_n)\in Z_{\mathcal F,p}$ and put
	\[
	s_N(a)=\sum_{n=1}^N a_ne_n.
	\]
	By \eqref{eq:comb-partial},
	\[
	\sup_N\|s_N(a)\|=\|a\|_{\mathcal F,p}.
	\]
	For $x^*\in X^*$ we claim that the scalar sequence $x^*(s_N(a))$ converges.  Indeed, if $M>N$, then $s_M(a)-s_N(a)$ is supported after $N$, so
	\[
	\begin{aligned}
		|x^*(s_M(a)-s_N(a))|
		&=|(x^*-P_N^*x^*)(s_M(a)-s_N(a))|\\
		&\leq 2\|a\|_{\mathcal F,p}\,\|x^*-P_N^*x^*\|.
	\end{aligned}
	\]
	The last factor tends to zero because the basis is shrinking.  Hence
	\[
	\Theta(a)(x^*)=\lim_{N\to\infty}x^*(s_N(a))
	\]
	defines an element of $X^{**}$ with
	\[
	\|\Theta(a)\|\leq\|a\|_{\mathcal F,p}.
	\]
	Conversely, for $x^*\in B_{X^*}$,
	\[
	\Theta(a)(P_N^*x^*)=x^*(s_N(a)),
	\]
	and $\|P_N^*x^*\|\leq1$.  Taking the supremum first over $x^*$ and then over $N$ gives
	\[
	\|\Theta(a)\|\geq\sup_N\|s_N(a)\|=\|a\|_{\mathcal F,p}.
	\]
	Thus $\Theta$ is an isometry.
	
	To prove surjectivity, take $x^{**}\in X^{**}$ and define
	\[
	a_n=x^{**}(e_n^*).
	\]
	For every $N$ and every $x^*\in B_{X^*}$,
	\[
	\left|x^*\left(\sum_{n=1}^N a_ne_n\right)\right|
	=|x^{**}(P_N^*x^*)|
	\leq\|x^{**}\|.
	\]
	Therefore
	\[
	\sup_N\left\|\sum_{n=1}^Na_ne_n\right\|\leq\|x^{**}\|,
	\]
	so $a\in Z_{\mathcal F,p}$.  Moreover $\Theta(a)$ and $x^{**}$ agree on each $e_n^*$ and hence on their norm-dense linear span in $X^*$.  Thus $\Theta(a)=x^{**}$.
	
	Finally, the basis of $X$ is not boundedly complete.  Hence there is a scalar sequence whose partial sums are bounded in $X$ but do not converge in $X$.  By \eqref{eq:comb-partial}, this sequence represents an element of $Z_{\mathcal F,p}\setminus X_{\mathcal F,p}$.  The inclusion is therefore proper.
\end{proof}

The following theorem is the main point of the section.

\begin{theorem}[Compact-family obstruction]\label{thm:comb-large}
	Let $\mathcal F$ be a compact combinatorial large family and let $1\leq p<\infty$.  Put
	\[
	Z=Z_{\mathcal F,p}.
	\]
	For $n\in\N$, let $e_n^*\in Z^*$ be the $n$th coordinate functional.  Then $(e_n^*)$ is a normalized weakly null sequence, and no subsequence is strongly normal.
	
	More precisely, for every $B=\{b_1<b_2<\cdots\}\in[\N]^\infty$, if
	\[
	D_B=\left\{x\in Z:\sum_{j=1}^\infty |x_{b_j}|<\infty\right\},
	\]
	then
	\begin{equation}\label{eq:comb-maximal-distance}
		\sup_{x\in S_Z}\dist(x,D_B)=1.
	\end{equation}
\end{theorem}

\begin{proof}
	Since $\{n\}\in\mathcal F$, the coordinate functional $e_n^*$ has norm one.  We first prove normality.  Let $x=(x_n)\in Z$ and suppose that $x_n\not\to0$.  Then there are $\varepsilon>0$ and $M\in[\N]^\infty$ such that
	\[
	|x_n|\geq\varepsilon\qquad(n\in M).
	\]
	Given $k\in\N$, largeness provides $F_k\in\mathcal F$ with $F_k\subset M$ and $|F_k|=k$.  Hence
	\[
	\|x\|_{\mathcal F,p}
	\geq\left(\sum_{n\in F_k}|x_n|^p\right)^{1/p}
	\geq\varepsilon k^{1/p},
	\]
	which is impossible as $k\to\infty$.  Therefore $x_n\to0$ for every $x\in Z$, and consequently
	\[
	e_n^*\xrightarrow{w^*}0\quad\text{in }Z^*.
	\]
	
	We record that the convergence is actually weak.  Put $X=X_{\mathcal F,p}$.  By \Cref{prop:comb-bidual}, $Z=X^{**}$.  The coordinate functional on $Z$ is the canonical image in $X^{***}$ of the coordinate functional $e_n^*\in X^*$.  The already proved convergence
	\[
	x^{**}(e_n^*)\to0\qquad(x^{**}\in X^{**})
	\]
	says exactly that $(e_n^*)$ is weakly null in $X^*$.  Since the canonical embedding $X^*\to X^{***}=Z^*$ is bounded linear, it is weak-to-weak continuous.  Thus $(e_n^*)$ is weakly null in $Z^*$.
	
	Fix now $B=\{b_1<b_2<\cdots\}\in[\N]^\infty$.  Let
	\[
	X_B=\overline{\spanlin}\{e_n:n\in B\}^{\,Z},
	\qquad
	Z_B=P_BZ.
	\]
	After reindexing $B$ increasingly, these spaces are respectively the separable and unrestricted spaces associated with the compact combinatorial family
	\[
	\mathcal F_B
	=\bigl\{A\in[\N]^{<\infty}:\{b_j:j\in A\}\in\mathcal F\bigr\}.
	\]
	Therefore \Cref{prop:comb-bidual} applied to $\mathcal F_B$ gives
	\[
	X_B\subsetneq Z_B.
	\]
	Let
	\[
	Q_B:Z_B\longrightarrow Z_B/X_B
	\]
	be the quotient map.  Since the quotient is nonzero, $\|Q_B\|=1$.  Consequently, for every $\eta>0$ there exists $u_{B,\eta}\in S_{Z_B}$ such that
	\begin{equation}\label{eq:comb-near-one}
		\dist(u_{B,\eta},X_B)
		=\|Q_Bu_{B,\eta}\|>1-\eta.
	\end{equation}
	
	If $y\in D_B$, then
	\[
	\sum_{n\in B}|y_n|<\infty,
	\]
	so $P_By\in\ell_1(B)$.  We have $\ell_1(B)\subset X_B$: indeed, if $z\in\ell_1(B)$, then
	\[
	\left\|\sum_{\substack{n\in B\\ n>N}}z_ne_n\right\|_{\mathcal F,p}
	\leq\left(\sum_{\substack{n\in B\\ n>N}}|z_n|^p\right)^{1/p}
	\leq\sum_{\substack{n\in B\\ n>N}}|z_n|
	\longrightarrow0.
	\]
	Thus
	\begin{equation}\label{eq:comb-domain-projection}
		P_B(D_B)\subset X_B.
	\end{equation}
	Since $P_B$ is contractive and $P_Bu_{B,\eta}=u_{B,\eta}$, for every $y\in D_B$ we obtain
	\[
	\begin{aligned}
		\|u_{B,\eta}-y\|
		&\geq\|P_B(u_{B,\eta}-y)\|\\
		&=\|u_{B,\eta}-P_By\|\\
		&\geq\dist(u_{B,\eta},X_B)\\
		&>1-\eta.
	\end{aligned}
	\]
	Hence
	\[
	\dist(u_{B,\eta},D_B)>1-\eta.
	\]
	Because $0\in D_B$, every $x\in S_Z$ satisfies $\dist(x,D_B)\leq1$.  Letting $\eta\downarrow0$ proves \eqref{eq:comb-maximal-distance}.  In particular $D_B$ is not dense.  Since $B$ was arbitrary, no subsequence of $(e_n^*)$ is strongly normal.
\end{proof}

\begin{remark}\label{rem:comb-supremum}
	The quantitative conclusion in \eqref{eq:comb-maximal-distance} is deliberately stated as a supremum.  The argument does not require, and in this generality does not provide, a unit vector $u$ for which $\dist(u,D_B)=1$.  Recall that a closed subspace $W\subset Z$ is \emph{proximinal} if, for every $z\in Z$, there is $w\in W$ such that $\|z-w\|=\dist(z,W)$.  Exact attainment would follow, for example, from norm attainment of the quotient map or from proximinality of $X_B$ in $Z_B$, but such an additional hypothesis is not part of the theorem.  For the classical unrestricted Schreier space considered separately by explicit block methods, one can construct distance-one witnesses directly.
\end{remark}

\begin{corollary}[Summability exponents in the combinatorial construction]\label{cor:combp}
	Write $r$ for the convexification exponent of the space $Z_{\mathcal F,r}$, to distinguish it from the summability exponent. Under the hypotheses of \Cref{thm:comb-large}, its coordinate sequence has no strongly $p$-normal subsequence for every $1\leq p\leq r$. For every infinite $B$,
	\[
	\sup_{u\in S_{Z_{\mathcal F,r}}}\dist(u,D_{B,p}((e_n^*)))=1
	\qquad(1\leq p\leq r).
	\]
\end{corollary}
\begin{proof}
	If $y\in D_{B,p}$, then $P_By\in\ell_p(B)\subset\ell_r(B)$. Every $z\in\ell_r(B)$ belongs to $X_B$, since its coordinate tails have $Z_{\mathcal F,r}$ norm at most their $\ell_r$ norm, which tends to zero. Hence $P_B(D_{B,p})\subset X_B$. For the vectors $u_{B,\eta}$ of \eqref{eq:comb-near-one}, contractivity of $P_B$ gives $\dist(u_{B,\eta},D_{B,p})\geq\dist(u_{B,\eta},X_B)>1-\eta$. The upper bound is one because zero is in the domain. Let $\eta\downarrow0$.
\end{proof}
This argument covers all summability exponents up to the fixed convexification exponent, including its endpoint. It makes no assertion for $p>r$, and does not supply the simultaneous all-finite-exponent conclusion for a single fixed combinatorial space. The logarithmic weighted constructions in \Cref{thm:allp,thm:allpmodels} do supply that conclusion.

\subsection{Higher-order Schreier families}
We now apply the preceding theorem to the transfinite Schreier hierarchy introduced by Alspach and Argyros \cite{AlspachArgyros}.  We recall one standard recursive realization.
Here $\omega_1$ denotes the first uncountable ordinal.  An ordinal is a
\emph{successor} if it has the form $\beta+1$ and is a nonzero \emph{limit
	ordinal} if it is not a successor.  Since every $\alpha<\omega_1$ is
countable, every nonzero limit $\alpha<\omega_1$ admits a strictly increasing
sequence $(\alpha_n)$ with supremum $\alpha$.  For nonempty finite sets
$E,F\subset\N$, we write
\[
E<F\quad\Longleftrightarrow\quad \max E<\min F.
\]
Put
\[
\mathcal S_0=\{\varnothing\}\cup\{\{n\}:n\in\N\},
\qquad
\mathcal S_1=\{\varnothing\}\cup
\{F\subset\N:0<|F|\leq\min F\}.
\]
If $\alpha<\omega_1$, define
\[
\mathcal S_{\alpha+1}
=\left\{
\bigcup_{i=1}^k F_i:
k\in\N,\quad F_i\in\mathcal S_\alpha\setminus\{\varnothing\},
k\leq\min F_1,
F_1<\cdots<F_k
\right\}\cup\{\varnothing\}.
\]
For a nonzero limit ordinal $\alpha<\omega_1$, fix a strictly increasing sequence $(\alpha_n)$ with $\sup_n\alpha_n=\alpha$ and set
\[
\mathcal S_\alpha
=\{\varnothing\}\cup
\left\{F\neq\varnothing:\text{there is }n\leq\min F
\text{ with }F\in\mathcal S_{\alpha_n}\right\}.
\]
A family $\mathcal F\subset[\N]^{<\infty}$ is \emph{spreading} if
\[
\{n_1<\cdots<n_k\}\in\mathcal F,\quad n_i\leq m_i\ (1\leq i\leq k)
\quad\Longrightarrow\quad
\{m_1<\cdots<m_k\}\in\mathcal F.
\]
It is called \emph{regular} if it is compact, hereditary and spreading. Each
$\mathcal S_\alpha$ is regular.  We shall also use the standard
\emph{almost-monotone property}: if $\beta<\alpha<\omega_1$, then there is
$N$ such that
\begin{equation}\label{eq:schreier-almost-monotone}
	F\in\mathcal S_\beta,
	\quad N\leq\min F
	\quad\Longrightarrow\quad
	F\in\mathcal S_\alpha.
\end{equation}
These facts are part of the standard theory of generalized Schreier families; see \cite{AlspachArgyros}.

For $1\leq\alpha<\omega_1$ and $1\leq p<\infty$, define the unrestricted $p$-convexified Schreier space
\begin{equation}\label{eq:higher-schreier-Z}
	Z_{\alpha,p}
	=\left\{x\in\K^{\N}:
	\sup_{F\in\mathcal S_\alpha}
	\left(\sum_{n\in F}|x_n|^p\right)^{1/p}<\infty
	\right\}.
\end{equation}
When $\alpha=1$, this is the unrestricted Schreier space usually denoted by $Z_p$ in the literature \cite{BirdLaustsen}.

\begin{corollary}[A transfinite Schreier hierarchy]\label{cor:higher-schreier}
	Let $1\leq\alpha<\omega_1$ and $1\leq p<\infty$.  In $Z_{\alpha,p}^*$ the coordinate functionals $(e_n^*)$ form a normalized weakly null sequence with no strongly normal subsequence.  Moreover, for every $B\in[\N]^\infty$,
	\[
	\sup_{x\in S_{Z_{\alpha,p}}}
	\dist\left(
	x,
	\left\{z\in Z_{\alpha,p}:\sum_{n\in B}|z_n|<\infty\right\}
	\right)=1.
	\]
\end{corollary}

\begin{proof}
	It is enough to verify that $\mathcal S_\alpha$ is large. Fix $M\in[\N]^\infty$
	and $k\in\N$. If $\alpha=1$, set $N=1$. If $\alpha>1$, apply
	\eqref{eq:schreier-almost-monotone} with $\beta=1$ and choose $N$ accordingly. Select
	\[
	m_1<\cdots<m_k
	\qquad(m_j\in M)
	\]
	so far out that $m_1\geq\max\{N,k\}$.  Then
	\[
	F=\{m_1,\ldots,m_k\}\in\mathcal S_1
	\]
	because $|F|=k\leq m_1=\min F$. If $\alpha=1$, this is the required
	membership; otherwise \eqref{eq:schreier-almost-monotone} gives
	$F\in\mathcal S_\alpha$. Thus $\mathcal S_\alpha$ is large. The conclusion
	follows from \Cref{thm:comb-large}.
\end{proof}

\begin{remark}
	The case $\alpha=0$ is excluded for a necessary reason.  Here $\mathcal S_0$ contains only the empty set and singletons, so
	\[
	Z_{0,p}=\ell_\infty.
	\]
	The coordinate functionals are not weak-star null on $\ell_\infty$, since the constant vector $(1,1,\ldots)$ evaluates to one at every coordinate.  Thus the largeness assumption in \Cref{thm:comb-large} captures a genuine requirement for normality.
\end{remark}

\begin{remark}
	The proof separates two roles which are useful in searching for further examples.  Compactness supplies the proper bidual enlargement
	\[
	X_{\mathcal F,p}\subsetneq Z_{\mathcal F,p},
	\]
	while largeness forces every element of $Z_{\mathcal F,p}$ to vanish coordinstewise.  The first property creates vectors outside the separable coordinate core on every infinite set of coordinates; the second converts the coordinate evaluations into a normal, in fact weakly null, sequence.  This mechanism is therefore distinct from the partial-sum growth estimates used in the weighted constructions of the preceding sections.
\end{remark}

\section{Stability mechanisms}
\begin{theorem}[Lifting through a quotient]\label{thm:quotient}
	Let $Q:Y\to X$ be a bounded surjective linear operator between Banach spaces. If $(f_n)\subset S_{X^*}$ is normal and has no strongly normal subsequence, then
	\[
	g_n=\frac{Q^*f_n}{\|Q^*f_n\|}
	\]
	has the same properties in $Y^*$. If $(f_n)$ is weakly null, so is $(g_n)$.
\end{theorem}
\begin{proof}
	The open mapping theorem applies because $Q$ is a bounded surjection between Banach spaces. In particular $Q(B_Y(0,1))$ is an open neighborhood of zero, so it contains $B_X(0,c)$ for some $c>0$. Here the balls are open. For $f\in X^*$, the adjoint is $Q^*f=f\circ Q$, and
	\begin{equation}\label{eq:adjointlower}
		c\|f\|\leq\|Q^*f\|\leq\|Q\|\|f\|.
	\end{equation}
	For the upper estimate, $|f(Qy)|\leq\|f\|\|Q\|\|y\|$. For the lower estimate, the ball inclusion gives
	\[
	\|Q^*f\|=\sup_{\|y\|<1}|f(Qy)|
	\geq\sup_{\|x\|<c}|f(x)|=c\|f\|.
	\]
	Set $a_n=\|Q^*f_n\|$. Since $\|f_n\|=1$, we have $c\leq a_n\leq\|Q\|$. Therefore the normalizations are well defined and $\|g_n\|=1$. For fixed $y\in Y$,
	\[
	|g_n(y)|=\frac{|f_n(Qy)|}{a_n}\leq\frac{|f_n(Qy)|}{c}\longrightarrow0,
	\]
	so $(g_n)$ is normal. If $(f_n)$ is weakly null and $\Phi\in Y^{**}$, then $\Psi=\Phi\circ Q^*$ belongs to $X^{**}$, because $|\Psi(f)|\leq\|\Phi\|\|Q\|\|f\|$. Hence $|\Phi(g_n)|\leq c^{-1}|\Psi(f_n)|\to0$.
	
	For any $B\in\G$ and $y\in Y$, comparison term by term yields
	\[
	\frac1{\|Q\|}\sum_{n\in B}|f_n(Qy)|
	\leq\sum_{n\in B}|g_n(y)|
	\leq\frac1c\sum_{n\in B}|f_n(Qy)|.
	\]
	Consequently $D_B(g)=Q^{-1}(D_B(f))$. If $D_B(g)$ were dense, then for every $x\in X$ choose $y\in Y$ with $Qy=x$ and $y_r\in D_B(g)$ with $y_r\to y$. Continuity would give $Qy_r\to x$, and each $Qy_r$ belongs to $D_B(f)$. Thus $D_B(f)$ would be dense in $X$, contradicting the hypothesis.
\end{proof}

\begin{corollary}\label{cor:lineartransfer}
	If $\Bcal(X)\cup\{0\}$ contains a closed subspace isomorphic to a Banach space $V$, then so does $\Bcal(Y)\cup\{0\}$ for every Banach space $Y$ admitting a bounded surjection onto $X$.
\end{corollary}
\begin{proof}
	Define $\widehat Q:\ell_\infty(X^*)\to\ell_\infty(Y^*)$ by $\widehat Q((h_n))=(Q^*h_n)$. Taking the supremum over $n$ in \eqref{eq:adjointlower} gives
	\[
	c\|(h_n)\|_\infty\leq\|\widehat Q((h_n))\|_\infty
	\leq\|Q\|\|(h_n)\|_\infty.
	\]
	Let $Z$ be the given closed subspace. If $\widehat Qz_r$ converges, the lower bound makes $(z_r)$ Cauchy in $Z$, so $z_r\to z\in Z$ and $\widehat Qz_r\to\widehat Qz$. Thus $\widehat Q(Z)$ is closed and isomorphic to $Z$. For $z=(h_n)\neq0$ in $Z$, the lower estimate preserves a positive lower bound on the term norms, and the upper estimate preserves boundedness. The argument with $\Phi\circ Q^*$ proves weak nullity. Finally $D_B((Q^*h_n))=Q^{-1}(D_B(h))$; the comparison of normalization factors and the density contradiction in \Cref{thm:quotient} prove the required extraction failure.
\end{proof}
In particular the extraction failure is invariant under isomorphisms of the underlying Banach spaces, and therefore under equivalent renormings. The associated closed-linear-family assertion is preserved up to isomorphism.

\begin{theorem}[Perturbations summable at every vector]\label{thm:perturb}
	Let $(f_n)\subset S_{X^*}$ be normal with no strongly normal subsequence. Suppose $(h_n)\subset X^*$ satisfies
	\[
	\sum_n|h_n(x)|<\infty\quad(x\in X),
	\qquad\sup_n\|h_n\|\leq\rho<1.
	\]
	Then $g_n=(f_n+h_n)/\|f_n+h_n\|$ is normal and, for every $B\in\G$,
	\[
	D_B(g)=D_B(f).
	\]
	If $(f_n)$ is weakly null, then $(g_n)$ is weakly null as well.
\end{theorem}
\begin{proof}
	The triangle inequality and its reverse give $1-\rho\leq\|f_n+h_n\|\leq1+\rho$, so the denominators are uniformly positive and bounded. Since $\sum_n|h_n(x)|<\infty$ for every fixed $x$, its terms tend to zero. Thus
	\[
	|g_n(x)|\leq\frac{|f_n(x)|+|h_n(x)|}{1-\rho}\longrightarrow0,
	\]
	and $(g_n)$ is normal. To compare domains, for every finite subset $F\subset B$ the triangle inequalities give
	\begin{align*}
		\sum_{n\in F}|(f_n+h_n)(x)|&\leq\sum_{n\in F}|f_n(x)|+\sum_{n\in B}|h_n(x)|,\\
		\sum_{n\in F}|f_n(x)|&\leq\sum_{n\in F}|(f_n+h_n)(x)|+\sum_{n\in B}|h_n(x)|.
	\end{align*}
	The last perturbation sum is finite. Taking suprema over finite $F\subset B$ proves equivalence of finiteness of the two series. The bounds $1-\rho\leq\|f_n+h_n\|\leq1+\rho$ show that normalization does not change convergence, proving $D_B(g)=D_B(f)$.
	
	For weak nullity of the perturbation, let $\mathcal H$ consist of all finite sums $\sum_{n\in F}\varepsilon_nh_n$ with $|\varepsilon_n|=1$. For each fixed $x\in X$,
	\[
	\sup_{H\in\mathcal H}|H(x)|\leq\sum_{n=1}^\infty|h_n(x)|<\infty.
	\]
	The uniform boundedness principle gives $K<\infty$ with $\|H\|\leq K$ for all $H\in\mathcal H$. Apply \Cref{lem:weak} with $A(m)=K$, for which $A(m)/m\to0$. Thus $(h_n)$ is weakly null. If $(f_n)$ is also weakly null, then for every $\Phi\in X^{**}$,
	\[
	|\Phi(g_n)|\leq\frac{|\Phi(f_n)|+|\Phi(h_n)|}{1-\rho}\longrightarrow0.
	\]
	This proves the final assertion.
\end{proof}
The hypotheses hold if $\sum_n\|h_n\|<\infty$ and $\sup_n\|h_n\|<1$. More generally, for any bounded operator $R:X\to\ell_1$ with $\|R\|<1$, the functionals $h_n(x)=(Rx)_n$ satisfy them. Thus the perturbations need not be summable in operator norm. This stability statement concerns pointwise absolutely summable perturbations; it does not assert openness under arbitrary small perturbations in the supremum norm on sequences.

\begin{proposition}[Stability at finite exponents]\label{prop:pstability}
	The quotient conclusion of \Cref{thm:quotient} holds for failure of strong $p$-normality at any fixed finite $p$, and for non-density of $D_{B,<\infty}$ for every $B$. The closed-subspace transfer of \Cref{cor:lineartransfer} holds with $\mathcal B_{\mathrm{all}}$ in place of $\Bcal$.
	
	For a normal sequence $(f_n)$, the perturbation conclusion holds at a fixed $p$ if $\sup_n\|h_n\|\leq\rho<1$ and $(h_n(x))\in\ell_p$ for every $x$: then $D_{B,p}(g)=D_{B,p}(f)$. Weak nullity is preserved when present. Under the original pointwise $\ell_1$ assumption, all finite-exponent domains, and their unions, are preserved simultaneously.
\end{proposition}
\begin{proof}
	For the quotient, retain the constants $c\leq\|Q^*f_n\|\leq\|Q\|$ from \Cref{thm:quotient}. Raising the termwise estimates to the $p$th power gives
	\[
	\|Q\|^{-p}\sum_{n\in B}|f_n(Qy)|^p
	\leq\sum_{n\in B}|g_n(y)|^p
	\leq c^{-p}\sum_{n\in B}|f_n(Qy)|^p.
	\]
	Thus $D_{B,p}(g)=Q^{-1}(D_{B,p}(f))$. Taking unions commutes with preimages and gives the union identity. If either preimage were dense, continuity and surjectivity of $Q$ would make the corresponding domain dense, by the approximation argument in \Cref{thm:quotient}. The bounded-below sequence map $\widehat Q$ in \Cref{cor:lineartransfer} preserves closedness and seminormalization; the domain identities prove its assertion for $\mathcal B_{\mathrm{all}}$.
	
	For perturbations, the bounds $1-\rho\leq\|f_n+h_n\|\leq1+\rho$ still apply. Membership of $(h_n(x))_{n\in B}$ in $\ell_p$ and the vector-space property of $\ell_p$ show that $(f_n(x)+h_n(x))_{n\in B}$ belongs to $\ell_p$ exactly when $(f_n(x))_{n\in B}$ does. Uniformly bounded normalization factors preserve this equivalence. Also $h_n(x)\to0$, giving normality of $g$.
	
	To prove weak nullity, define bounded finite-rank maps $R_N:X\to\ell_p$ by $R_Nx=(h_1(x),\ldots,h_N(x),0,\ldots)$. For every $x$, $\sup_N\|R_Nx\|_p<\infty$ by hypothesis. Uniform boundedness supplies $K=\sup_N\|R_N\|<\infty$. For $m$ distinct indices and unimodular scalars, H\"older's inequality now gives
	\[
	\left\|\sum_{j=1}^m\varepsilon_jh_{n_j}\right\|
	\leq K m^{1-1/p}.
	\]
	Since $Km^{1-1/p}/m\to0$, \Cref{lem:weak} proves that $(h_n)$ is weakly null. Adding it to a weakly null sequence and dividing by factors bounded away from zero preserves weak nullity. Finally pointwise $\ell_1$ summability implies pointwise $\ell_p$ summability for every finite $p$, so all the domain identities hold simultaneously; taking unions proves the last assertion.
\end{proof}

\section{Applications beyond the initial sequence spaces}
With a weight satisfying \eqref{eq:allpweight}, every quotient construction in this section also supplies the simultaneous finite-exponent conclusion, by \Cref{thm:allpmodels}, \Cref{cor:allpfamilies} amd \Cref{prop:pstability}. The closed families transfer up to isomorphism. The exact distance-one witnesses are asserted in the original models; an arbitrary quotient lifting is asserted to preserve non-density, without an isometric distance claim.
Fix a Banach space $X$ supplied by \Cref{thm:block,thm:atomic,thm:compactmeasure} or \Cref{thm:continuousfamilies}. Every bounded surjection onto $X$ yields examples by \Cref{thm:quotient}, and closed linear families lift by \Cref{cor:lineartransfer}. The following constructions give explicit surjections rather than only embeddings.

\subsection{Direct sums and complemented copies}
For any Banach space $V$ and $1\leq r<\infty$, put $\|(x,v)\|=(\|x\|^r+\|v\|^r)^{1/r}$ on $X\oplus_rV$; for $r=\infty$ use $\max\{\|x\|,\|v\|\}$. The map $Q(x,v)=x$ satisfies $\|Q(x,v)\|\leq\|(x,v)\|$ in every case. The map $Jx=(x,0)$ is an isometry and $QJx=x$, proving surjectivity. More generally, suppose a Banach space $Y$ has a bounded projection $P:Y\to Z\subset Y$ and an isomorphism $U:Z\to X$. Then $Q=UP$ is bounded with $\|Q\|\leq\|U\|\|P\|$. Given $x\in X$, the vector $z=U^{-1}x\in Z$ satisfies $Qz=UPz=Uz=x$, so $Q$ is onto. A complemented subspace means the range of a bounded linear projection $P$ satisfying $P^2=P$. Merely containing an uncomplemented copy does not justify this particular transfer argument.

\subsection{Bochner function spaces}
Let $(\Omega,\Sigma,\mu)$ be a measure space admitting $A\in\Sigma$ with $0<\mu(A)<\infty$. For $1\leq r<\infty$, the Banach space $L_r(\mu;X)$ consists of strongly measurable $X$-valued functions with norm $(\int_\Omega\|f\|^r\,d\mu)^{1/r}<\infty$, modulo almost-everywhere equality. For $r=\infty$ the norm is the essential supremum of $\|f\|$. Strong measurability means almost-everywhere pointwise approximation by measurable simple functions. A strongly measurable function is Bochner integrable when the integral of its norm is finite; its integral is the norm limit of integrals of simple functions and satisfies $\|\int f\,d\mu\|\leq\int\|f\|\,d\mu$. Standard background on this integral is given in \cite{DiestelUhl}.

Define $Qf=\mu(A)^{-1}\int_A f\,d\mu$. For $1<r<\infty$, H\"older's inequality with $r'=r/(r-1)$ gives
\begin{align*}
	\|Qf\|&\leq\frac1{\mu(A)}\int_A\|f(\omega)\|\,d\mu(\omega)\\
	&\leq\frac1{\mu(A)}\left(\int_A\|f\|^r\,d\mu\right)^{1/r}
	\left(\int_A1^{r'}\,d\mu\right)^{1/r'}
	\leq\mu(A)^{-1/r}\|f\|_{L_r(\mu;X)}.
\end{align*}
For $r=1$, directly $\|Qf\|\leq\mu(A)^{-1}\|f\|_{L_1}$; for $r=\infty$, $\int_A\|f\|\,d\mu\leq\mu(A)\|f\|_{L_\infty}$, so $\|Qf\|\leq\|f\|_{L_\infty}$. These estimates also justify Bochner integrability on $A$ in every case and show that $Q$ is independent of the chosen almost-everywhere representative.

For $x\in X$, put $Jx=\ind_Ax$. This is a simple function with norm $\mu(A)^{1/r}\|x\|$ when $r<\infty$, and norm $\|x\|$ when $r=\infty$. Its integral on $A$ is $\mu(A)x$, so $QJx=x$. Thus $Q$ is onto and every one of these Bochner spaces has the asserted dual sequences. The range space $X$ is part of the construction; this argument makes no such claim for scalar $L_r[0,1]$ with finite $r$.

\subsection{Continuous vector-valued functions}
Let $K$ be a nonempty compact Hausdorff space. The Banach space $C(K,X)$ consists of continuous maps $K\to X$, with uniform norm. For any $t_0\in K$, define $Qf=f(t_0)$. Then $\|Qf\|\leq\sup_{t\in K}\|f(t)\|=\|f\|_\infty$. For $x\in X$, the constant function $Jx(t)=x$ satisfies $\|Jx\|_\infty=\|x\|$ and $QJx=x$, proving surjectivity. Hence $C(K,X)^*$ has the required sequences and inherits the closed linear families.

\subsection{Spaces of bounded operators}
Let $A$ be a nonzero Banach space and let $\mathcal L(A,X)$ denote the bounded linear operators with operator norm. Choose $a_0\in S_A$. The functional $\lambda a_0\mapsto\lambda$ has norm one on $\operatorname{span}\{a_0\}$; Hahn--Banach extends it to $a^*\in S_{A^*}$ with $a^*(a_0)=1$. Then $Q(T)=T(a_0)$ satisfies $\|Q(T)\|\leq\|T\|$. For $x\in X$, define the rank-one operator $T_x(a)=a^*(a)x$. The estimate $\|T_x(a)\|\leq\|a\|\|x\|$ gives $\|T_x\|\leq\|x\|$, while $T_x(a_0)=x$ gives the reverse inequality. Hence $\|T_x\|=\|x\|$ and $Q(T_x)=x$, proving surjectivity.

\subsection{Projective tensor products}
Let $V\neq\{0\}$ be Banach. The projective tensor product $X\widehat\otimes_\pi V$ is the completion of the algebraic tensor product for
\[
\|z\|_\pi=\inf\left\{\sum_{j=1}^m\|x_j\|\|v_j\|:
z=\sum_{j=1}^m x_j\otimes v_j\right\}.
\]
Choose $v_0\in S_V$ and $v^*\in S_{V^*}$ with $v^*(v_0)=1$. The map
\[
Q\left(\sum_jx_j\otimes v_j\right)=\sum_jv^*(v_j)x_j
\]
is well defined by the linearization of the bilinear map $(x,v)\mapsto v^*(v)x$. For every representation of $z$ as a finite tensor sum,
\[
\|Qz\|=\left\|\sum_jv^*(v_j)x_j\right\|
\leq\sum_j|v^*(v_j)|\|x_j\|
\leq\sum_j\|v_j\|\|x_j\|.
\]
Taking the infimum over representations gives $\|Qz\|\leq\|z\|_\pi$. If $z_r$ is a Cauchy sequence in the algebraic tensor product, this estimate makes $Qz_r$ Cauchy in the Banach space $X$; its limit defines the unique continuous extension of $Q$ to the completion, independently of the approximating sequence. Since $Q(x\otimes v_0)=v^*(v_0)x=x$, the extension is onto. Moreover $\|x\otimes v_0\|_\pi\leq\|x\|$, while the contractive map $Q$ gives the reverse inequality, so $x\mapsto x\otimes v_0$ is an isometric right inverse.

\subsection{Spaces of measures}
Let $K$ be a compact Hausdorff space with $|K|\geq\cc$. Write $M(K)$ for the Banach space of finite regular scalar Borel measures, with total variation norm. For a finite set $F\subset K$,
\[
\sum_{t\in F}|\mu(\{t\})|\leq|\mu|(K).
\]
Hence the atomic-coordinate map
\[
Q:M(K)\to\ell_1(K),\qquad Q\mu=(\mu(\{t\}))_{t\in K}
\]
is linear and contractive. To see that its values belong to $\ell_1(K)$, take the supremum of the displayed inequality over finite $F$, which is precisely the definition of the $\ell_1(K)$ norm. For $a\in\ell_1(K)$, the sets $\{t:|a(t)|\geq1/j\}$ are finite for every $j$; otherwise the finite subsums would be arbitrarily large. Their union contains every nonzero coordinate, so the support is countable. Enumerate it as $\{t_1,t_2,\ldots\}$ and set $\mu_a=\sum_ja(t_j)\delta_{t_j}$. The tail has variation norm at most $\sum_{j>N}|a(t_j)|\to0$, so the series converges in the Banach space $M(K)$. In particular its limit is a regular measure. Evaluation on each singleton is continuous in variation norm, and hence $\mu_a(\{t\})=a(t)$. Thus $Q\mu_a=a$. The triangle inequality gives $\|\mu_a\|\leq\|a\|_1$, and contractivity of $Q$ gives $\|a\|_1\leq\|\mu_a\|$, proving equality and surjectivity.

By \Cref{thm:atomiclinear} and \Cref{cor:lineartransfer}, $\Bcal(M(K))\cup\{0\}$ contains a closed subspace isomorphic to $\ell_\infty(K)$ (indeed isometric, since this quotient has an isometric right inverse). Explicitly, if $J:a\mapsto\mu_a$ is the right inverse, then for $f\in\ell_1(K)^*$,
\[
\|Q^*f\|\leq\|f\|,
\qquad\|Q^*f\|\geq\sup_{\|a\|_1\leq1}|(Q^*f)(Ja)|
=\sup_{\|a\|_1\leq1}|f(a)|=\|f\|.
\]
Thus the termwise adjoint preserves the isometry of the atomic linear family. In particular this holds for $K=[0,1]$. The resulting sequences belong to $M(K)^*$. This atomic quotient argument does not provide continuous representing functions on $K$. Section~\ref{sec:compactmeasure} supplies such representations for its explicitly chosen compact sets. Neither statement concerns sequences in $M(K)$ viewed as the dual of $C(K)$.

\subsection{Function spaces with infinitely many blocks}
One may also take $E_k=L_{r_k}(A_k,\mu_k)$, where $1\leq r_k\leq\infty$ and these Banach spaces are nonzero. Then \eqref{eq:blockspace} is the norm
\[
\sup_{0<|F|<\infty}\frac1{\phi(|F|)}
\sum_{k\in F}\|f|_{A_k}\|_{L_{r_k}(\mu_k)}
\]
on functions over the disjoint union of the measure spaces. \Cref{thm:block} applies to any chosen norm-one continuous functional on each block. For an explicit integral choice, assume $A_k$ contains a measurable $B_k$ with $0<\mu_k(B_k)<\infty$. For $1\leq r_k\leq\infty$, put
\[
\xi_k(g)=\mu_k(B_k)^{1/r_k-1}\int_{B_k}g\,d\mu_k,
\qquad 1/\infty=0.
\]
The same H\"older estimates as above show $|\xi_k(g)|\leq\|g\|_{r_k}$. The function $g=\mu_k(B_k)^{-1/r_k}\ind_{B_k}$ has norm one and satisfies $\xi_k(g)=1$, including the endpoint $r_k=\infty$. Thus $\|\xi_k\|=1$. These choices produce concrete integral counterexamples. The abstract block theorem also applies without such a specified finite-measure set and covers other norm-one functionals on the blocks.

\section{Boundaries of the conclusions and further questions}
The results concern abundance of extraction counterexamples. They do not imply that no strongly normal sequences exist elsewhere in the same dual. For instance, if $X=M_\phi(\ell_2)$, evaluation on the first block maps $X$ onto $\ell_2$. The coordinate functionals of $\ell_2$ are strongly normal, since the finitely supported vectors have finite summability and are dense. Their pullbacks are strongly normal on $X$. Indeed the block projection $Q$ has norm one and isometric right inverse, so its adjoint preserves the unit norms of the coordinate functionals. Their summability domain is $Q^{-1}(D)$, where $D$ is the dense domain in $\ell_2$. To prove this preimage dense, take any nonempty open $U\subset X$. The open mapping theorem makes $Q(U)$ a nonempty open subset of $\ell_2$, so it meets $D$. A preimage in $U$ of a point of that intersection belongs to $U\cap Q^{-1}(D)$. Thus every nonempty open set meets the pullback domain. Thus the same dual has both behaviors.

Similarly, every $\ell_1(\Gamma)$ with $\Gamma$ infinite has a quotient $\ell_1$ by coordinate restriction to a countably infinite subset. Directly, the corresponding coordinate evaluations $(g_n)$ satisfy $\sum_n|g_n(x)|\leq\|x\|_1$ for all $x$, so they are strongly normal. This separation between existence and extraction is stressed in \cite[Remark~2.3]{Kakol}.

The hypotheses on $\phi$ have distinct roles. Unboundedness provides the vanishing coefficients $1/\phi(m)$ in the obstruction. Sublinear growth yields weak nullity through signed-sum estimates. Concavity supplies the decreasing increments used to construct a single unit witness for each subsequence. Dropping these assumptions without a replacement argument is not justified. For example $\phi(m)=m$ gives a supremum-type block space in which the block evaluations need not even be weak-star null: choose a unit vector in each block on which its functional is at least $1/2$.

The constructions establish separated families and closed linear families up
to normalization. They do not prove that the counterexamples contain a dense
$G_\delta$ subset (a dense countable intersection of open sets) or an open
subset of any ambient space of normal sequences,
nor do they establish any measure-theoretic notion of genericity. In
particular, spaceability is a statement about a closed linear subspace of
$\ell_\infty(X^*)$, not about density of counterexamples among all normalized
weak-star null sequences.

The following are directions for further investigation, rather than assertions of established novelty or formally verified open problems in the literature.
\begin{question}
	For which increasing unbounded sublinear weights that are not concave can one obtain the exact distance-one conclusion in \Cref{thm:block}? What weaker hypotheses allow equivalent concave weights or different witnesses?
\end{question}
\begin{question}
	Can one characterize the largest closed linear subspaces contained in $\Bcal(M_\phi(E))\cup\{0\}$ for a fixed separable block $E$? Theorem~\ref{thm:spaceability} gives an isometric copy of $E^*$, but does not assert maximality.
\end{question}
\begin{question}
	What additional conditions on a prescribed normal sequence guarantee that every one of its subsequences admits the bounded-combination witnesses of \Cref{lem:obstruction}? The criterion is sufficient; no necessity statement is claimed here.
\end{question}
\begin{question}
	For which compact hereditary large families $\mathcal F$ is the supremum in \eqref{eq:comb-maximal-distance} attained for every $B\in[\N]^\infty$? In particular, can one characterize those families for which each $D_B$ admits a unit vector at distance exactly one?
\end{question}

\section*{Declarations}

\noindent\textbf{Competing interests.}
The authors declare that they have no competing interests.

\medskip

\noindent\textbf{Generative AI and AI-assisted technologies.} The main conceptual contributions of this work were developed by the authors.  During the preparation of this manuscript, generative AI tools were used to assist with exploratory calculations, consistency checks, organization of arguments, and editorial improvements. All AI-assisted material retained in the manuscript was independently reviewed and verified by the authors, who take full responsibility for the content of the work.

\end{document}